\documentclass{article}
\usepackage{graphicx,subcaption}
\usepackage{mathtools}
\mathtoolsset{showonlyrefs}
\usepackage{amssymb}
\usepackage{amsmath}
\usepackage{amsthm}
\usepackage{xcolor,soul}
\usepackage{fancyhdr}
\usepackage{epstopdf}
\usepackage[colorlinks=true,citecolor=magenta,linkcolor=blue]{hyperref}
\usepackage{comment} 

\makeatletter
\let\@fnsymbol\@arabic
\makeatother

\usepackage[]{geometry}
\definecolor{greenEE}{RGB}{0, 128, 0}

\newtheorem{theorem}{Theorem}
\newtheorem{lemma}{Lemma}
\newtheorem{proposition}{Proposition}
\newtheorem{remark}{Remark}

\newcommand{\dd}{\mathrm{d}}
\newcommand{\norm}[1]{\left\|#1\right\|}
\newcommand{\init}{\mathrm{in}}

\usepackage{tikz}

\usetikzlibrary{positioning}
\usetikzlibrary{arrows}
\usetikzlibrary{arrows.meta}
\usetikzlibrary{calc}
\usetikzlibrary{shapes}

\graphicspath{ {./figures/} }

\title{Existence, regularity, and asymptotic stability in a hybrid SIR model with viral load dynamics}
\author{Jacopo Borsotti$^{1,2}$ and Mattia Fontana$^3$ \\ \footnotesize{$^1$Simon Fraser University, Burnaby, Canada ({\tt jacopo\_borsotti@sfu.ca})} \\ 
\footnotesize{$^2$Alpsolut S.r.l., Livigno, Italy} \\ \footnotesize{$^3$KU Leuven, Leuven, Belgium ({\tt mattia.fontana@kuleuven.be})}}
\date{}

\begin{document}

\maketitle

\begin{abstract}
We study a hybrid susceptible--infectious--recovered (SIR) model coupling macroscopic population dynamics with a kinetic description of individual viral loads. Using semigroup methods and a fixed-point argument, we establish global existence, uniqueness, positivity, and continuous dependence on initial data. We also investigate solution regularity, showing that the recovered population develops a biologically consistent singular component concentrated at zero viral load, thereby motivating a measure-valued formulation. We characterize the equilibria and establish their global asymptotic stability through a Kinetic Reproduction Number, which determines the threshold between disease extinction and epidemic persistence. Specifically, the disease-free equilibrium is globally exponentially stable below the critical threshold and globally asymptotically stable at criticality, with a sharp algebraic convergence rate of order $t^{-1}$. Above the threshold, the endemic equilibrium is globally exponentially attractive for all initial conditions with a nonzero infectious population. We further provide a probabilistic interpretation of the Kinetic Reproduction Number in terms of the underlying viral load dynamics. Notably, equilibria of the full model arise from a balance between macroscopic and kinetic processes and need not be equilibria of either component separately. Finally, numerical simulations based on a structure-preserving scheme illustrate our analytical findings. This scheme is designed to account for the Dirac delta of the recovered measure at zero viral load. 
\end{abstract}



\tableofcontents

\section{Introduction} 

The origins of compartmental epidemic modeling can be traced back to the seminal work of Kermack and McKendrick \cite{KerMcK}. Since then, numerous models based on systems of ordinary differential equations (ODEs) have been developed to describe increasingly complex epidemiological phenomena, including secondary infections \cite{KakPugSenSot}, disease severity \cite{Bor}, the interaction of different timescales \cite{JarKuePugSen1}, and the possible extinction of host populations \cite{BorJarSen}. Despite their effectiveness, classical compartmental models typically describe populations through aggregate quantities and therefore cannot explicitly capture the distribution of individual characteristics, such as viral load \cite{DelLoyTos,DelLoyTos2}, that may significantly influence disease transmission. Kinetic approaches offer a natural framework to overcome this limitation by describing the evolution of such characteristics at the population level. Particularly promising are hybrid models, which couple macroscopic equations governing transitions between epidemiological compartments with kinetic equations describing the evolution of individual-level variables relevant to disease transmission \cite{BonTosZan}. For instance, \cite{BonBorFon} introduced an SIR-type model incorporating individuals' opinions regarding protective behaviors, whose evolution is driven by social interactions occurring on a graphon \cite{Gla}. This modeling framework was shown to reproduce multiple epidemic waves without explicit external forcing, as well as the spontaneous emergence of opinion leaders \cite{BonBor}.

Despite their modeling potential, hybrid kinetic--compartmental systems pose significant mathematical challenges. The coupling between macroscopic population dynamics and the evolution of probability distributions introduces nonlinear and nonlocal interactions, while the kinetic operators may exhibit degeneracies or generate singular components. These features make the analysis of fundamental properties, such as existence, uniqueness, positivity, regularity, and long-term behavior, considerably more involved than in classical compartmental models. Motivated by these challenges, the present work develops a rigorous mathematical analysis of a hybrid susceptible--infectious--recovered (SIR) model incorporating individual viral load dynamics. In particular, we account for the different biological mechanisms governing viral load evolution in the infectious and recovered compartments through distinct Fokker--Planck-type operators. The resulting system is studied in a measure-valued framework, which allows us to accommodate the singularities arising from the kinetic evolution. By exploiting semigroup methods and fixed-point arguments, we establish well-posedness and investigate the regularity and asymptotic behavior of solutions. We further characterize the equilibria and introduce a \emph{Kinetic Reproduction Number} that provides a threshold for the epidemic dynamics. 

The remainder of this paper is organized as follows. In Section \ref{sec:model_prelim_res}, we introduce the hybrid SIR model and discuss the assumptions on the initial conditions. We then distinguish between \emph{local equilibria}, corresponding to equilibria of the kinetic dynamics, and \emph{global equilibria}, corresponding to stationary solutions of the fully coupled system. We also establish the existence, uniqueness, and regularity properties of solutions. In particular, we prove that the infected viral load distribution admits an $L^1$ density for positive times, whereas the recovered distribution develops a singular component concentrated at zero viral load, represented by a Dirac delta. In Section \ref{sec:trends}, we investigate the long-time behavior of the model. We introduce the Kinetic Reproduction Number, which governs the long-time dynamics of the model. When $\mathcal{R}_{\mathrm{kin}}<1$, the disease-free equilibrium is globally exponentially stable, while at the critical threshold $\mathcal{R}_{\mathrm{kin}}=1$, it remains globally asymptotically stable, with an algebraic convergence rate of order $t^{-1}$. When $\mathcal{R}_{\mathrm{kin}}>1$, the endemic equilibrium is globally exponentially attractive for all initial conditions with a nonzero infectious population. We also provide a probabilistic interpretation of the Kinetic Reproduction Number in terms of the underlying viral load dynamics. Furthermore, we show that the global equilibria are not local equilibria, quantifying this discrepancy through the $1$-Wasserstein distance. This behavior contrasts with that observed in other hybrid epidemic models \cite{BonTosZan,BonBorFon}. Finally, in Section \ref{sec:num}, we present numerical simulations based on a structure-preserving scheme \cite{ParZan} to illustrate the theoretical results. In particular, we adapt the method of \cite{BonBorFon} to explicitly represent the atom of the recovered measure at zero viral load and compute the Kinetic Reproduction Number and the endemic equilibrium directly, using their semigroup characterization. Notably, the simulations show that the viral load timescale alone can move the system across the epidemic threshold. 

\section{A hybrid SIR model} \label{sec:model_prelim_res} 

Let us start by describing our SIR model with viral load. We consider a population initially composed by a large number of individuals, each characterized by a viral load $v \in \mathcal{I} = [0,1]$; i.e., we assume that the maximum viral load is bounded by the environment carrying capacity that, without loss of generality, we assume to be equal to $1$. The population is composed of: 
\begin{itemize}
    \item susceptible ($S$) agents that can contract the disease and whose viral load is equal to $0$; 
    \item infectious agents ($I$) that are responsible for the spread of the disease and whose viral load varies according to suitable microscopic interactions; 
    \item removed ($R$) agents that are healing and can no longer spread the disease, their viral load tends to decrease over time.  
\end{itemize}
Define the set of these three compartments as $\mathcal{C} = \{S, I, R\}$. 

Following a kinetic approach, we consider a distribution $f_J=f_J(t,v) \ge 0$ such as the quantity $f_J(t,v) \dd v$ counts the number of agents in the compartment $J \in \mathcal{C}$ that at time $t$ their viral load belongs to $[v,v+\dd v]$. The number of agents in the compartment $J$ is 
\begin{equation} \label{eq:rho_J}
    \rho_J(t) = \int_\mathcal{I} f_J(t,v) \dd v. 
\end{equation}
Without loss of generality, we may assume that $\sum_{J \in \mathcal{C}} \rho_J(0)=1$. The time evolution of the functions $f_J$ is then obtained by coupling a compartmental epidemiological description with the kinetic evolution of the viral load \cite{BonTosZan, BonBorFon}. Denoting with $\mathbf{f} = (f_J)_{J\in\mathcal{C}}$ the vector distribution function of the three compartments, their evolution is described by the multi-species kinetic model\footnote{Through this work, $\mathbb{R}_+=[0, +\infty)$ and will be used to indicate the temporal domain.}
\begin{equation} \label{eq:kinetic_system_generic}
    \partial_t \mathbf{f} = \mathbf{E}(\mathbf{f},\mathbf{f}) + \frac{1}{\eta} \mathbf{Q}(\mathbf{f},\mathbf{f}), \qquad t \in \mathbb{R}_+,\; v \in \mathcal{I}, 
\end{equation}
where $\eta>0$, the non-kinetic operator $\mathbf{E}(\mathbf{f},\mathbf{f}) = (E_J(f_J,\mathbf{f}))_{J\in\mathcal{C}}$ models the exchanges between compartments, and the kinetic operator $\mathbf{Q}(\mathbf{f},\mathbf{f}) = (Q_J(f_J, \mathbf{f}))_{J\in\mathcal{C}}$ models the evolution of $v$ inside the population. 

Inspired by the macroscopic SIR model analyzed in \cite{JarKuePugSen2}, we model the compartmental exchanges through the integral operators 
\begin{equation} \label{eq:operator_E}
\begin{split}
    E_S(f_S,\mathbf{f})(t,v) &= -\frac{f_S(t,v)}{\sum_{J \in \mathcal{C}} \rho_J(t)} \int_\mathcal{I} \beta_{SI}(v_*) f_I(t,v_*) \dd v_* + \varepsilon \delta_0 \sum_{J \in \mathcal{C}} \rho_J(t) - \varepsilon f_S(t,v), \\
    E_I(f_I,\mathbf{f})(t,v) &= \frac{f_S(t,v)}{\sum_{J \in \mathcal{C}} \rho_J(t)} \int_\mathcal{I} \beta_{SI}(v_*) f_I(t,v_*) \dd v_* - \gamma_{IR}(v) f_I(t,v) - \varepsilon f_I(t,v), \\
    E_R(f_R,\mathbf{f})(t,v) &= \gamma_{IR}(v) f_I(t,v) - \varepsilon f_R(t,v), \\
\end{split}
\end{equation}
defined for any $t \in \mathbb{R}_+$ and $v \in \mathcal{I}$.\footnote{A macroscopic counterpart of \eqref{eq:operator_E}, reported in Eq. \eqref{eq:system_macro_constant}, was analyzed in \cite{JarKuePugSen2} assuming $0<\varepsilon \ll1$ and exploiting Geometric Singular Perturbation Theory \cite{Kue, Wec}.} In system  \eqref{eq:operator_E}, $\beta_{SI}(v)$ is a not identically zero, nonnegative, bounded, continuous, and nondecreasing function that models the transition rate of agents between the compartments $S$ and $I$, giving a measure of the impact of viral load on the interactions between susceptible and infectious individuals. Similarly, $\gamma_{IR}(v)$ is a not identically zero, nonnegative, bounded, continuous, and nonincreasing function modeling the transition of agents between the compartments $I$ and $R$. The terms $\varepsilon \delta_0 \sum_{J \in \mathcal{C}} \rho_J(t)$, $\varepsilon f_S(t,v)$, $\varepsilon f_I(t,v)$, and $\varepsilon f_R(t,v)$ model birth and mortality;\footnote{As in \cite{JarKuePugSen2}, the model deliberately does not explicitly account for disease-induced mortality, as our objective is to investigate the mathematical implications of coupling compartmental epidemic dynamics with kinetic dynamics in a sufficiently simple yet nontrivial setting.} $\delta_0$ denotes the Dirac delta concentrated at $v=0$, which ensures that newborns have a zero viral load.\footnote{Due to the presence of the Dirac delta, in general, system \eqref{eq:operator_E} should be interpreted in the sense of measures. We will provide more details later.} 

Concerning the viral load, it varies due to processes occurring inside a person's body. Therefore, in our setting $\mathbf{Q}(\mathbf{f},\mathbf{f}) = \mathbf{Q}(\mathbf{f})$ and $(Q_J(f_J, \mathbf{f}))_{J\in\mathcal{C}} = (Q_J(f_J))_{J\in\mathcal{C}}$. In particular, since the viral load of susceptible individuals does not vary, $Q_S(f_S) = 0$. Consider an infected individual with viral load $v \in \mathcal{I}$. Their viral load varies according to the microscopic process 
\begin{equation} \label{eq:v_micro_I}
    v ' = v + \lambda (1-v) - \mu v + \sqrt{v(1-v)} \theta. 
\end{equation}
Here, $\lambda \in (0,1)$ characterizes the strength of the (deterministic) viral replication within the host's cells, while $\mu \in (0,1)$ characterizes the strength of the (deterministic) effect of the host's immune system in suppressing the virus. The centered random variable $\theta$, with finite variance $\sigma^2>0$, models fluctuations due to the intrinsic randomness of viral replication and immune-mediated viral clearance. Moreover, $\sqrt{v(1-v)}$ encodes the relevance of such diffusion; for example, individuals with extreme viral load ($v \approx 0,1$) diffuse less. We remark that this choice does not necessarily preserve the admissible interval $\mathcal I$, however admissibility is recovered \emph{a posteriori} in the quasi-invariant limit described below \cite{Tos}, therefore no pointwise invariance of $\mathcal I$ is required at the level of the microscopic interactions. Consider now a recovered individual with viral load $v \in \mathcal{I}$. Their viral load varies according to the microscopic process 
\begin{equation} \label{eq:v_micro_R}
    v ' = v - \mu v + \sqrt{v(1-v)} \theta, 
\end{equation}
meaning that, on average, $v$ decreases toward $0$. 

Employing standard methods of kinetic theory \cite{ParTos_book} and resorting to the derivation of the classical linear Boltzmann equation for elastic rarefied gases \cite{Cer}, one can show that the temporal variation of the distribution function $f_I$ depends on a sequence of elementary interactions of type \eqref{eq:v_micro_I}. This allows us to derive a weak formulation for collisional-like operators and then perform a quasi-invariant limit procedure to derive a reduced model of Fokker--Planck-type, defining the operator $Q_I$ \cite{CorParTos}:\footnote{For sake of brevity, we do not describe these calculations in details since these techniques are nowadays standard. The interested reader can consult \cite{BonBorFon,BonBor,ParTos} for more detailed explanations.}
\begin{equation} \label{eq:Q_I}
    Q_I(f_I) = \partial_v \Big(\big(\mu v - \lambda(1-v)\big) f_I\Big) + \frac{\sigma^2}{2} \partial^2_v \Big(v (1-v) f_I\Big), \qquad t\in \mathbb{R}_+, \; v \in \mathcal{I}.
\end{equation}
For sufficiently regular solutions, this Fokker--Planck equation is coupled with the following no-flux boundary conditions, understood in the trace sense: 
\begin{align} \label{eq:no_flux_Q_I}
\begin{cases}
    v(1-v) f_I(t,v)\Big|_{v=0, v=1} = 0, \quad & t\in \mathbb{R}_+, \; v \in \mathcal{I}, \\ 
    \big(\mu v - \lambda(1-v)\big) f_I(t,v) + \frac{\sigma^2}{2} \partial_v \big(v(1-v)f_I(t,v)\big)\Big|_{v=0, v=1} = 0, \quad & t\in \mathbb{R}_+, \; v \in \mathcal{I}.
\end{cases}
\end{align}

Concerning $f_R$, an analogous procedure based on the microscopic interaction rule \eqref{eq:v_micro_R} leads to the Fokker--Planck operator
\begin{equation} \label{eq:Q_R}
    Q_R(f_R) = \partial_v \Big(\mu v f_R\Big) + \frac{\sigma^2}{2} \partial^2_v \Big(v (1-v) f_R\Big), \qquad t\in \mathbb{R}_+, \; v \in \mathcal{I}. 
\end{equation}
Unlike the infectious compartment, the corresponding kinetic dynamics admits an absorbing boundary at $v=0$. Indeed, both the drift and diffusion coefficients vanish at this endpoint, so that individuals reaching $v=0$ remain there under the kinetic evolution. Consequently, even if the initial distribution $f_R$ is absolutely continuous with respect to the Lebesgue measure, its evolution may develop a singular component concentrated at $v=0$. To account for this possibility, we interpret the kinetic operators in the space $\mathcal{M}(\mathcal{I})$ of finite signed Radon measures equipped with the total variation norm $\norm{\cdot}_{\mathrm{TV}}$. Throughout the analysis, we denote by $\nu_I$, $\nu_R$, and $\nu_S$ the measure-valued distributions of the infectious, recovered, and susceptible populations, respectively. When absolute continuity is established, we identify the corresponding measures with their densities whenever convenient. More precisely, for every $\varphi\in C^2(\mathcal{I})$, their action is
defined in the weak sense by
\begin{equation}\label{eq:Q_I_weak}
    \left\langle Q_I(\nu_I),\varphi\right\rangle  =  \int_{\mathcal{I}} \left[\big(\lambda(1-v)-\mu v\big)\varphi'(v) +\frac{\sigma^2}{2}v(1-v)\varphi''(v)
    \right]\nu_I(\dd v)
    = \left\langle \nu_I,Q_I^\dagger\varphi\right\rangle 
\end{equation}
and
\begin{equation}\label{eq:Q_R_weak}
    \left\langle Q_R(\nu_R),\varphi\right\rangle  = \int_{\mathcal{I}} \left[ -\mu v\varphi'(v) +\frac{\sigma^2}{2}v(1-v)\varphi''(v) \right]\nu_R(\dd v)
    = \left\langle \nu_R,Q_R^\dagger\varphi\right\rangle. 
\end{equation}
Here, $\langle\cdot,\cdot\rangle$ denotes the duality pairing between measures and test functions. These identities define the forward operators $Q_I$ and $Q_R$ in the weak sense, through duality with the backward generators $Q_I^\dagger$ and $Q_R^\dagger$ of the corresponding Jacobi-type diffusions.

Importantly, the constants $\lambda$, $\mu$, and $\sigma^2$ appearing in Eqs. \eqref{eq:Q_I} and \eqref{eq:Q_R} are rescaled versions of those appearing in Eqs. \eqref{eq:v_micro_I} and \eqref{eq:v_micro_R}, therefore $\lambda$ and $\mu$ do not have to be lower than $1$. 

\subsection{Initial conditions and measures system} \label{sec:initial_conditions}

For any $J \in \mathcal{C}$, define $\nu_J^\init = \nu_J(0)$. Importantly, $\nu_S^\init=\rho_S^\init \delta_0$ since the viral load of susceptible individuals is equal to $0$. Moreover, since $Q_S(\nu_S) = 0$, then $\nu_S(t)=\rho_S(t) \delta_0$ for any $t \in \mathbb{R}_+$. In other words, susceptible individuals are indistinguishable and $\nu_S$ is fully described by its mass $\rho_S$.

From an epidemiological perspective, when the epidemic begins, there are no removed individuals, hence $\nu_R^\init = 0$. Moreover, almost all individuals are susceptible, therefore $\rho_I^\init > 0$ is small, implying that $\rho_S^\init\approx 1$. Concerning $\nu_I^\init$, it can have different expressions. Anyway, the analytical results that we will prove hold for more generic initial conditions. 

It is immediate to verify, by choosing the test function $\varphi(v) = 1$ in the corresponding weak formulations, that both kinetic operators $Q_I$ and $Q_R$ preserve the total mass of their respective distributions. Moreover, since the contributions of $\mathbf{E}$ \eqref{eq:operator_E} cancel out when analyzing the total mass, we have $\sum_{J \in \mathcal{C}} \rho_J(t)=1$. 

Combining all previous observations, we can work in a measure-valued setting. Specifically, our hybrid model can be written as
\begin{equation}\label{eq:kinetic_measure_system}
\begin{cases}
\displaystyle
\frac{\dd}{\dd t} \rho_S(t)
= -\rho_S(t)B(t)+\varepsilon\bigl(1-\rho_S(t)\bigr),\\
\displaystyle
\partial_t\nu_I(t)
= \rho_S(t) B(t)\delta_0-q\nu_I(t) + \frac{1}{\eta}Q_I\nu_I(t),\\
\displaystyle
\partial_t\nu_R(t)
= \gamma_{IR}\nu_I(t)-\varepsilon\nu_R(t)+\frac{1}{\eta}Q_R\nu_R(t),
\end{cases}
\end{equation}
where we defined 
\begin{equation} \label{eq:definitions}
    B(t) = \langle \nu_I(t),\beta_{SI}\rangle, \qquad q(v)=\gamma_{IR}(v)+\varepsilon. 
\end{equation}

\subsection{Local and global equilibria} \label{sec:equilibria}

Simple calculations show that the unique steady state (with mass normalized to $1$) of the Fokker--Planck equation \eqref{eq:Q_I} is the beta measure 
\begin{equation} \label{eq:beta}
    \frac{1}{\textnormal{B}\left(\frac{2 \lambda}{\sigma^2}, \frac{2 \mu}{\sigma^2}\right)} v^{-1+\frac{2 \lambda}{\sigma^2}} (1-v)^{-1+\frac{2 \mu}{\sigma^2}} \dd v
\end{equation}
where $\textnormal{B}$ denotes the Beta function. On the other hand, the steady state of \eqref{eq:Q_R} is the Dirac delta $\delta_0$. Again, this is the only equilibrium with mass equal to $1$, indeed, for any nonnegative stationary measure $\nu$, choosing the test function $\varphi(v)=v$ gives $0=\langle Q_R(\nu),v\rangle =- \mu\int_{\mathcal{I}}v\;\nu( \dd v)$, which implies that $\nu$ is concentrated at $v=0$.

Consider now the complete epidemiological model \eqref{eq:kinetic_measure_system}. We call \emph{local equilibrium} $\nu_J^ \mathrm{eq} = \nu_J^ \mathrm{eq}(t)$ any measure that reached the steady state of $Q_J$. Trivially, $\nu_S$ is always a local equilibrium. On the other hand,
\begin{equation} \label{eq:localequilibria_I_R}
    \nu_I^ \mathrm{eq}(t) = \rho_I(t) \frac{1}{\textnormal{B}\left(\frac{2 \lambda}{\sigma^2}, \frac{2 \mu}{\sigma^2}\right)} v^{-1+\frac{2 \lambda}{\sigma^2}} (1-v)^{-1+\frac{2 \mu}{\sigma^2}} \dd v , \qquad \nu_R^ \mathrm{eq}(t) = \rho_R(t) \delta_0, \qquad t \in \mathbb{R}_+. 
\end{equation}
Moreover, we call \emph{global equilibrium} $\boldsymbol{\nu}^\infty$ any vector measure such that $\mathbf{E}(\boldsymbol{\nu}^\infty,\boldsymbol{\nu}^\infty) + \frac{1}{\eta} \mathbf{Q}(\boldsymbol{\nu}^\infty)=\mathbf{0}$. 

\subsection{Analytical properties} \label{sec:ana_prop}

In this section, we establish the well-posedness and regularity properties of the hybrid model \eqref{eq:kinetic_measure_system}. Let $\mathcal{M}_+(\mathcal{I})$ denote the positive cone of $\mathcal{M}(\mathcal{I})$, note that for nonnegative measures $\norm{\nu}_{\mathrm{TV}}=\langle\nu,1\rangle$. Let $P_I(t)$ and $P_R(t)$ denote the Markov semigroups associated with the forward operators $Q_I/\eta$ and $Q_R/\eta$, respectively.\footnote{More precisely, the corresponding backward Jacobi operators $Q_I^\dagger/\eta$ and $Q_R^\dagger/\eta$ generate conservative Feller semigroups on $C(\mathcal I)$ \cite{EthKur,Eth}. The forward semigroups $P_I(t)$ and $P_R(t)$ are defined as their duals on $\mathcal M(\mathcal I)$. Since the backward semigroups are strongly continuous on $C(\mathcal I)$, their duals are weak-$*$ continuous on $\mathcal M(\mathcal I)$.} These semigroups are weak-$*$ continuous, preserve nonnegative measures and their total masses, and are contractions in the total variation norm. More precisely, $\norm{P_J(t)\nu}_\mathrm{TV} \leq \norm{\nu}_\mathrm{TV}$ for all $J \in \{I,R\}$ and $\nu \in \mathcal{M}(\mathcal{I})$, with equality whenever $\nu \in \mathcal{M}_+(\mathcal{I})$. We prove now two fundamental results. 

\begin{theorem} \label{teo:wellposedness_kinetic}
Let $\rho_S^\init \ge 0$, $\nu_I^\init,\nu_R^\init \in\mathcal{M}_+(\mathcal{I})$ such that $\rho_S^\init + \rho_I^\init + \rho_R^\init =1$. System \eqref{eq:kinetic_measure_system} admits a unique global nonnegative mild solution satisfying\footnote{Here, $C_{w^*}(\mathbb{R}_+;\mathcal{M}(\mathcal{I}))$ denotes the space of weakly-$*$ continuous measure-valued maps, i.e., maps $t\mapsto\nu(t)$ such that $t\mapsto\langle\nu(t),\varphi\rangle$ is continuous for every $\varphi\in C(\mathcal{I})$.}
\begin{equation}
    \rho_S, \rho_I, \rho_R\in C^1(\mathbb{R}_+), \quad \rho_S \ge 0, \quad \nu_I, \nu_R\in C_{w^*}\big(\mathbb{R}_+; \mathcal{M}_+(\mathcal{I}) \big). 
\end{equation}
Consequently $0\le\rho_J(t)\le 1$ for all $J\in \mathcal{C}$. Finally, solutions depend continuously on their initial data in total variation on every bounded time interval.
\end{theorem}

\begin{proof}
We divide the proof into four steps. 

\medskip

\textbf{Step 1: Mild formulation.} Consider the forward operator $L_I=Q_I/\eta - q$, since $q$ is bounded, nonnegative, and continuous, the Bounded Perturbation Theorem \cite[Theorem III.1.3]{EngNae} and the Feynman--Kac representation \cite{Pin} imply that $L_I$ defines a positive sub-Markov semigroup $T_I(t)$ on $\mathcal{M}(\mathcal{I})$ which is weak-$*$ continuous.\footnote{More precisely, $T_I(t)$ is defined as the dual of the backward semigroup $T_I^\dagger$ generated by $L_I^\dagger=Q_I^\dagger/\eta-q$. The Feynman--Kac representation, made explicit in the proof of Proposition \ref{prop:kinetic_regularization}, ensures positivity and the sub-Markov property, while weak-$*$ continuity follows by duality from the strong continuity of the backward semigroup, preserved under bounded perturbations.} Consider now $L_R=Q_R/\eta-\varepsilon$, since $\varepsilon$ is constant, the associated positive sub-Markov semigroup is simply $T_R(t)=e^{-\varepsilon t}P_R(t)$. Since the backward operators generate strongly continuous semigroups on $C(\mathcal I)$, the corresponding forward equations admit a variation-of-constants formulation by duality \cite{EthKur, Paz}. Although the forward semigroups are not necessarily strongly continuous in the total variation norm, Duhamel's principle can be formulated in the weak-$*$ sense. More precisely, the following integral terms are understood through their duality pairing with functions in $C(\mathcal I)$: 
\begin{equation} \label{eq:mild_I}
\nu_I(t) = T_I(t)\nu_I^\init + \int_0^t \rho_S(s)B(s)T_I(t-s)\delta_0 \dd s
\end{equation}
and 
\begin{equation} \label{eq:mild_R}
    \nu_R(t) = T_R(t)\nu_R^\init + \int_0^t T_R(t-s)\bigl(\gamma_{IR} \nu_I(s)\bigr)\dd s.
\end{equation}

\medskip 

\textbf{Step 2: Positivity, local existence, and regularity.} Define 
\begin{equation}
    \mathcal X =\mathbb R\times \mathcal M(\mathcal I)\times \mathcal M(\mathcal I)
\end{equation}
and equip it with the norm 
\begin{equation}
    \norm{\mathbf{X}}_{\mathcal{X}} = |\rho_S| + \norm{\nu_I}_{\mathrm{TV}} + \norm{\nu_R}_{\mathrm{TV}}.
\end{equation}
For $T>0$, let $\mathcal K_T$ denote the set of curves $\mathbf{X}=(\rho_S,\nu_I,\nu_R) \in C_{w^*}\big([0, T]; \mathcal{X}\big)$ satisfying
\begin{equation} \label{eq:fixed_point_set}
\begin{cases}
\mathbf{X}(0)=\mathbf{X}^\init=(\rho_S^\init, \nu_I^\init, \nu_R^\init),\\
\rho_S(t)\ge 0,\quad
\nu_I(t),\nu_R(t)\in\mathcal M_+(\mathcal I),\\
\displaystyle
\sup_{t\in[0,T]}\norm{\mathbf{X}(t)}_{\mathcal X}
\le 2.
\end{cases}
\end{equation}
We endow $\mathcal K_T$ with the metric
\begin{equation}
    d_T(\mathbf{X},\mathbf{Y}) = \sup_{t\in[0,T]} \norm{\mathbf{X}(t)-\mathbf{Y}(t)}_{\mathcal X}.
\end{equation}
This metric is well-defined, since the Uniform Boundedness Principle ensures that every weak-$*$ continuous curve on $[0,T]$ is uniformly bounded in the norm of $\mathcal X$. The set $\mathcal K_T$ is nonempty, since the constant curve $\mathbf{X}(t)=\mathbf{X}^\init$ belongs to it. Moreover, $(\mathcal K_T,d_T)$ is complete. Indeed, every Cauchy sequence with respect to $d_T$ converges uniformly in the norm of $\mathcal X$ to a curve that remains weak-$*$ continuous. Furthermore, positivity, the initial conditions, and all the bounds in \eqref{eq:fixed_point_set} are preserved under this convergence, since they define closed conditions.

For $\mathbf{X}\in\mathcal K_T$, define the positive quantities 
\begin{equation}
    B_\mathbf{X}(t)=\langle\nu_I(t),\beta_{SI}\rangle, \qquad H_\mathbf{X}(t)=\int_0^t \left( B_\mathbf{X}(s) +\varepsilon
    \right) \dd s,
\end{equation}
and the map $\boldsymbol{\Phi}=(\Phi_S,\Phi_I,\Phi_R)$ by (recall \eqref{eq:kinetic_measure_system}, \eqref{eq:mild_I}, and \eqref{eq:mild_R}) 
\begin{align}
    \Phi_S(\mathbf{X})(t) &= e^{-H_\mathbf{X}(t)} \left(
        \rho_S^\init+
        \varepsilon\int_0^t
        e^{H_\mathbf{X}(s)} \dd s
    \right), \label{eq:Phi_S}\\
    \Phi_I(\mathbf{X})(t)
    &=
    T_I(t)\nu_I^\init
    +
    \int_0^t
    \rho_S(s)B_\mathbf{X}(s)T_I(t-s)\delta_0 \dd s,
    \label{eq:Phi_I}\\
    \Phi_R(\mathbf{X})(t)
    &=
    T_R(t)\nu_R^\init
    +
    \int_0^t
    T_R(t-s)\big(\gamma_{IR}\nu_I(s)\big) \dd s.
    \label{eq:Phi_R}
\end{align}
Essentially, by applying the Banach Fixed-Point Theorem, we want to find a fixed point for $\Phi$, which is a nonnegative local mild solution of the kinetic system. To this end, we have to prove that $\Phi$ maps $\mathcal K_T$ into itself for sufficiently small $T>0$ and that it is a contraction. Finally, we will prove the $C^1$-regularity properties.

\smallskip
\textbf{Step 2a:} $\mathbf{\Phi(\mathcal K_T)\subseteq\mathcal K_T}.$ By construction, $\Phi_S(\mathbf{X})(0)=\rho_S^\init$, $\Phi_I(\mathbf{X})(0)=\nu_I^\init$, and $\Phi_R(\mathbf{X})(0)=\nu_R^\init$.
Eq. \eqref{eq:Phi_S} implies that $\Phi_S(\mathbf{X})(t) \ge 0$. This, together with the positivity of $T_I$ and $T_R$, gives $\Phi_I(\mathbf{X})(t) \ge 0$ and $\Phi_R(\mathbf{X})(t) \ge 0$. The weak-$*$ continuity of the kinetic semigroups, together with the continuity of the scalar source coefficients, ensures that $\Phi_I(\mathbf{X})$ and $\Phi_R(\mathbf{X})$ are weakly-$*$ continuous. The scalar component $\Phi_S(\mathbf{X})$ is continuous as well. It remains to prove the uniform bound. 

Since $\mathbf{X}\in\mathcal K_T$ is nonnegative, $0\le \rho_S(t)\le 2$ and $0\le B_\mathbf{X}(t) \le \norm{\beta_{SI}}_{L^\infty(\mathcal{I})}\nu_I(t)(\mathcal I) \le 2\norm{\beta_{SI}}_{L^\infty(\mathcal{I})}$. The contractivity of the semigroups therefore yields
\begin{align*}
    \norm{\Phi_I(\mathbf{X})(t)}_{\mathrm{TV}}
    &\le
    \nu_I^\init(\mathcal I)
    +4\norm{\beta_{SI}}_{L^\infty(\mathcal{I})} t,\\
    \norm{\Phi_R(\mathbf{X})(t)}_{\mathrm{TV}}
    &\le
    \nu_R^\init(\mathcal I)
    +2\norm{\gamma_{IR}}_{L^\infty(\mathcal{I})} t.
\end{align*}
Moreover, since $H_\mathbf{X}$ is nondecreasing, 
\begin{equation}
    0\le \Phi_S(\mathbf{X})(t)
    \le \rho_S^\init+\varepsilon t.
\end{equation}
Hence, 
\begin{equation} \label{eq:Phi_upper_bound}
    \norm{\boldsymbol{\Phi}(\mathbf{X})(t)}_{\mathcal X} \le 1 + (\varepsilon + 4\norm{\beta_{SI}}_{L^\infty(\mathcal{I})} +2\norm{\gamma_{IR}}_{L^\infty(\mathcal{I})})t. 
\end{equation}
In particular, if $T \le 1/\big(\varepsilon + 4\norm{\beta_{SI}}_{L^\infty(\mathcal{I})} +2\norm{\gamma_{IR}}_{L^\infty(\mathcal{I})}\big)$, then
\begin{equation}
    \sup_{t\in[0,T]} \norm{\boldsymbol{\Phi}(\mathbf{X})(t)}_{\mathcal X} \le 2.
\end{equation}

\smallskip
\textbf{Step 2b:} $\mathbf{\Phi}$ \textbf{is a contraction.}
Let $\mathbf{X},\mathbf{Y}\in\mathcal K_T$. We trivially have $|B_\mathbf{X}(t)-B_\mathbf{Y}(t)| \le \norm{\beta_{SI}}_{L^\infty(\mathcal{I})} d_T(\mathbf{X},\mathbf{Y})$. Therefore, 
\begin{align} 
    \norm{\Phi_I(\mathbf{X})(t)-\Phi_I(\mathbf{Y})(t)}_{\mathrm{TV}}
    &\le
    \int_0^t|\rho_S^\mathbf{X}(s) B_\mathbf{X}(s)-\rho_S^\mathbf{Y}(s) B_\mathbf{Y}(s)| \dd s \\ 
    &\le
    \int_0^t \Big[|\rho_S^\mathbf{X}(s)| |B_\mathbf{X}(s)- B_\mathbf{Y}(s)| + |B_\mathbf{Y}(s)| |\rho_S^\mathbf{X}(s)-\rho_S^\mathbf{Y}(s)| \Big]\dd s \\
    &\le 4\norm{\beta_{SI}}_{L^\infty(\mathcal{I})} Td_T(\mathbf{X},\mathbf{Y}). \label{eq:Phi_I_contraction}
\end{align}
Moreover,
\begin{align} 
    \norm{\Phi_R(\mathbf{X})(t)-\Phi_R(\mathbf{Y})(t)}_{\mathrm{TV}}
    &\le
    \int_0^t
    \norm{\gamma_{IR}(\nu_I^\mathbf{X}(s)-\nu_I^\mathbf{Y}(s))}_{\mathrm{TV}} \dd s \\
    &\le \norm{\gamma_{IR}}_{L^\infty(\mathcal{I})} Td_T(\mathbf{X},\mathbf{Y}). \label{eq:Phi_R_contraction}
\end{align}
Note also that $\Phi_S(\mathbf{X})(t)$ and $\Phi_S(\mathbf{Y})(t)$ satisfy 
\begin{equation}
    \frac{\dd}{\dd t}
    \bigl(\Phi_S(\mathbf{X})(t)-\Phi_S(\mathbf{Y})(t)\bigr)
    =
    -\big(B_\mathbf{X}(t) + \varepsilon\big)
    \big(\Phi_S(\mathbf{X})(t)-\Phi_S(\mathbf{Y})(t)\big)
    -(B_\mathbf{X}(t)-B_\mathbf{Y}(t))\Phi_S(\mathbf{Y})(t), 
\end{equation}
with the same initial value $\rho_S^\init$. Since $0\le\Phi_S(\mathbf{Y})(t)\le2$ for sufficiently small $T$, then
\begin{align} 
    |\Phi_S(\mathbf{X})(t)-\Phi_S(\mathbf{Y})(t)|
    &\le
    \int_0^t 
           |B_\mathbf{X}(s)-B_\mathbf{Y}(s)|
        \Phi_S(\mathbf{Y})(s)
        \dd s
    \\ &\le
    2 \norm{\beta_{SI}}_{L^\infty(\mathcal{I})} Td_T(\mathbf{X},\mathbf{Y}). \label{eq:Phi_S_contraction}
\end{align}
Finally, \eqref{eq:Phi_I_contraction}, \eqref{eq:Phi_R_contraction}, and \eqref{eq:Phi_S_contraction} imply 
\begin{equation}
    d_T(\boldsymbol{\Phi}(\mathbf{X})(t),\boldsymbol{\Phi}(\mathbf{Y})(t)) \le (6 \norm{\beta_{SI}}_{L^\infty(\mathcal{I})}+ \norm{\gamma_{IR}}_{L^\infty(\mathcal{I})}) T d_T(\mathbf{X}(t),\mathbf{Y}(t)),
\end{equation}
In conclusion, it suffices to choose $T<1/\big(6 \norm{\beta_{SI}}_{L^\infty(\mathcal{I})}+ \norm{\gamma_{IR}}_{L^\infty(\mathcal{I})}\big)$. 

\smallskip 
\textbf{Step 2c:} $\mathbf{C^1([0, T])}\textbf{--regularity}.$ Since $\beta_{SI}$ and $\gamma_{IR}$ are continuous and the measure-valued components are weakly-$*$ continuous, $t\mapsto\langle\nu_I(t),\beta_{SI}\rangle$ and $t\mapsto\langle \nu_I(t), \gamma_{IR}\rangle$ are continuous. Consequently, $\rho_S\in C^1([0,T])$ and satisfies the susceptible equation in system \eqref{eq:kinetic_measure_system} pointwise. Moreover  
\begin{align}
\frac{\dd}{\dd t}\rho_I(t)
&=\rho_S(t) B(t) - \langle \nu_I(t), \gamma_{IR}\rangle - \varepsilon \rho_I(t), \\
\frac{\dd}{\dd t}\rho_R(t)
&=\langle \nu_I(t), \gamma_{IR}\rangle - \varepsilon \rho_R(t), 
\end{align}
hence $\rho_I,\rho_R\in C^1([0,T])$. Note also that $\frac{\dd}{\dd t}(\rho_S(t)+\rho_I(t)+\rho_R(t))=0$. 

\medskip
\textbf{Step 3: Global existence.} We now show that the local solution constructed in \textbf{Step 2} can be extended to all positive times. Let $[0,T_{\max})$ be its maximal interval of existence and suppose, by contradiction, that $T_{\max}<+\infty$. Since the total population is conserved and normalized to one, positivity implies
\begin{equation}
    \norm{\mathbf{X}(t)}_{\mathcal X}
    =\rho_S(t)+\rho_I(t)+\rho_R(t)=1,
    \qquad 0\le t<T_{\max}.
\end{equation}
Consequently, the local fixed-point construction of \textbf{Step 2} can be restarted at any time $t_0<T_{\max}$, with an existence interval of length bounded below by a positive constant depending only on the model parameters, independently of $t_0$. Choosing $t_0$ sufficiently close to $T_{\max}$, the resulting local solution extends beyond $T_{\max}$, contradicting its maximality. Hence $T_{\max}=+\infty$, proving global existence.

\medskip
\textbf{Step 4: Continuous dependence on initial data and uniqueness.} Let $\mathbf{X}(t)=(\rho_S(t),\nu_I(t),\nu_R(t))$ and $\widetilde{\mathbf{X}}(t)= (\widetilde \rho_S (t), \widetilde \nu_I(t), \widetilde \nu_R(t))$ be two global nonnegative mild solutions, possibly corresponding to different initial data. Fix $T>0$, using Eqs. \eqref{eq:mild_I} and \eqref{eq:mild_R}, together with the contractivity of $T_I$ and $T_R$, we obtain 
\begin{align}
    \norm{\nu_I(t)-\widetilde \nu_I(t)}_{\mathrm{TV}}
    &\le
    \norm{\nu_I^\init-\widetilde \nu_I^\init}_{\mathrm{TV}}
    +\int_0^t
    |\rho_S^\mathbf{X}(s) B_\mathbf{X}(s)- \rho_S^{\widetilde{\mathbf{X}}}(s) B_{\widetilde{\mathbf{X}}}(s)| \dd s,\\
    \norm{\nu_R(t)-\widetilde \nu_R(t)}_{\mathrm{TV}}
    &\le
    \norm{\nu_R^\init-\widetilde \nu_R^\init}_{\mathrm{TV}}
    +\norm{\gamma_{IR}}_{L^\infty(\mathcal{I})}
    \int_0^t
    \norm{\nu_I(s)-\widetilde \nu_I(s)}_{\mathrm{TV}} \dd s.
\end{align}
Similarly, exploiting the first equation in \eqref{eq:kinetic_measure_system} we get 
\begin{equation}
    |\rho_S(t)-\widetilde \rho_S(t)|
    \le
    |\rho_S^\init-\widetilde \rho_S^\init|
    +
    \int_0^t
    \Big[
        |\rho_S^\mathbf{X}(s) B_\mathbf{X}(s)-\rho_S^{\widetilde{\mathbf{X}}}(s) B_{\widetilde{\mathbf{X}}}(s)|
        +\varepsilon
        |\rho_S^\mathbf{X}(s)-\rho_S^{\widetilde{\mathbf{X}}}(s)|
    \Big] \dd s.
\end{equation}
Now, define 
\begin{equation}
    D(t)=
    |\rho_S(t)-\widetilde \rho_S(t)|
    +\norm{\nu_I(t)-\widetilde \nu_I(t)}_{\mathrm{TV}}
    +\norm{\nu_R(t)-\widetilde \nu_R(t)}_{\mathrm{TV}}. 
\end{equation} 
The estimates reported in \textbf{Step 2b} allow us to get\footnote{In Eq. \eqref{eq:Phi_I_contraction} we worked with $d_T(\mathbf{X}, \widetilde{\mathbf{X}})$, however it can be simply replaced with $D(t)$.} 
\begin{equation}
    D(t)\le D^\init+C\int_0^tD(s) \dd s,
\end{equation}
where $C>0$ depends only on the model parameters. Finally, by Gronwall's inequality,
\begin{equation} \label{eq:continuous_dependence}
    D(t)\le D^\init e^{C t},
    \qquad t\in[0,T].
\end{equation}
This establishes continuous dependence on the initial data in total variation on every bounded time interval. Moreover, \eqref{eq:continuous_dependence} implies global uniqueness.
\end{proof}

\begin{proposition} \label{prop:kinetic_regularization}
Under the assumptions of Theorem \ref{teo:wellposedness_kinetic}, $\nu_I$ is absolutely continuous with respect to Lebesgue measure for every positive time, consequently it admits a nonnegative density $f_I$ belonging to $L^1(\mathcal{I})$, in particular $\sup_{t>0} \norm{f_I(t,\cdot)}_{L^1(\mathcal{I})} \le 1$ and $\norm{f_I(t,\cdot)}_{L^1(\mathcal{I})}=\rho_I(t)$. If, in addition,
$f_I^\init\in L^1(\mathcal{I})$, then $f_I\in L^\infty\big(\mathbb{R}_+;L^1(\mathcal{I})
\big)$. On the other hand, for every $t>0$, $\nu_R$ can be decomposed as
\begin{equation} \label{eq:recovered_decomposition}
    \nu_R(t, \dd v) = r(t,v)\dd v +A_R(t)\delta_0(\dd v),
\end{equation}
where $r(t,\cdot)\in L^1(\mathcal{I})$, $r(t,\cdot) \ge 0$ a.e., and $A_R(t) \ge 0$. Moreover, if $\rho_I^\init > 0$, then $A_R(t) > 0$.\footnote{Although both $\nu_I$ and $\nu_R$ remain finite nonnegative measures with uniformly bounded total variation, only $\nu_I$ admits an $L^1$ density at every positive time. Anyway, any singular component of $\nu_R^\init$ supported in $(0,1]$ is instantaneously regularized, while an atomic component at $v=0$ persists. Importantly, the identity $\norm{\nu_R(t)}_{\mathrm{TV}}=\rho_R(t)$ holds and all moment identities derived from the weak formulations remain valid in the presence of singular components.}
\end{proposition}

\begin{proof}
The diffusion associated with $Q_I^\dagger/\eta$
is the Jacobi process
\begin{equation}
    \dd V_t  = \frac{ \lambda-(\lambda+\mu)V_t}{\eta} \dd t + \frac{\sigma}{\sqrt{\eta}}
    \sqrt{V_t(1-V_t)} \dd W_t,
\end{equation}
and the corresponding transition probability admits a density with respect to Lebesgue measure for every $t>0$, including when the process $(V_t)_{t \ge 0}$ starts at an endpoint of $\mathcal{I}$ \cite[Eq. (4)]{JenSpa}.\footnote{Here, $(V_t)_{t \ge 0}$ is a stochastic process in $\mathcal{I}$, while $W_t$ is the standard Brownian motion. For every $t > 0$, $x \in \mathcal{I}$, and Borel set $B \subset \mathcal{I}$, its transition probability $P_I(t,x,B)=\mathbb{P}(V_t \in B \; | \; V_0=x)=\mathbb{P}_x(V_t \in B)$ is related to the semigroup $P_I(t)$ as $(P_I(t)\nu)(B)=\int_\mathcal{I}P_I(t,x,B)\nu(\dd x)$ for any $\nu \in \mathcal{M}(\mathcal{I})$. The fact that this transition probability admits a density means that $P_I(t,x,B)=\int_B p_I(t,x,v) \dd v$ for some nonnegative $p_I(t,x,\cdot) \in L^1(\mathcal{I})$ such that $\norm{p_I(t,x,\cdot)}_{L^1(\mathcal{I})}=1$. This implies that $P_I(t,x,\{0\})=P_I(t,x,\{1\})=0$.} Therefore, $P_I(t)$ maps finite measures into absolutely continuous measures for every $t>0$. The same property holds for $T_I(t)$, indeed, by the Feynman--Kac formula \cite{Pin}, the transition kernel associated with $T_I(t)$ satisfies for every $t>0$, $x\in\mathcal{I}$, and Borel set $B\subset \mathcal{I}$
\begin{equation}
    T_I(t,x,B)
    =
    \mathbb{E}_x\left[
        \exp\left(-\int_0^t q(V_s)\dd s\right)
        \mathbb{I}_{\{V_t\in B\}}
    \right]
    \le
    \mathbb{P}_x(V_t\in B)
    =
    P_I(t,x,B), 
\end{equation}
where $\mathbb E_x$ denotes expectation conditional on $V_0=x$. Consequently, if $B$ has zero Lebesgue measure, then
$P_I(t,x,B)=0$ and hence $T_I(t,x,B)=0$ for every $x\in\mathcal I$. We now consider the full evolution of the infectious agents. Recall Eq. \eqref{eq:mild_I}, the first term $T_I(t)\nu_I^\init$ is absolutely continuous for every $t>0$. Furthermore, $T_I(t-s)\delta_0$ is absolutely continuous for every $s<t$. Since the endpoint $s=t$ has zero Lebesgue measure in the time integral, the source term in Eq. \eqref{eq:mild_I} is also absolutely continuous. Therefore, the Radon--Nikodym Theorem implies that $\nu_I(t)$ admits an $L^1(\mathcal{I})$-density for every $t>0$. The remaining properties directly follow. 

For the recovered population, the diffusion associated with $Q_R/\eta$ is
\begin{equation}
    \dd V_t = -\frac{\mu}{\eta}V_t \dd t + \frac{\sigma}{\sqrt{\eta}} \sqrt{V_t(1-V_t)} \dd W_t.
\end{equation}
The endpoint $v=0$ is accessible and absorbing. More precisely, the transition kernel of the associated Wright--Fisher diffusion with one-sided mutation admits the decomposition
\begin{equation}
    P_R(t,x,\dd v)
    =p_R(t,x,v) \dd v+a_R(t,x)\delta_0(\dd v),
\end{equation}
for every $t>0$ and $x\in\mathcal I$, where $p_R(t,x,\cdot)\in L^1(\mathcal I)$ is nonnegative and $a_R(t,x)\in (0, 1]$ \cite[Supplementary Materials]{SanJenKosSpa}. Since $T_R(t)=e^{-\varepsilon t}P_R(t)$, for every $t>0$ and
$\nu\in\mathcal M(\mathcal I)$,
\begin{align}
    (T_R(t)\nu)(\dd v)
    &=
    e^{-\varepsilon t}
    \int_{\mathcal I}P_R(t,x,\dd v) \nu(\dd x)
    \notag\\
    &=
    e^{-\varepsilon t}
    \left[
        \int_{\mathcal I}
        p_R(t,x,v) \nu(\dd x)
    \right]\dd v
    +
    e^{-\varepsilon t}
    \left[
        \int_{\mathcal I}
        a_R(t,x) \nu(\dd x)
    \right]\delta_0(\dd v).
\end{align}
Thus, $T_R(t)$ maps every finite measure into the sum of an absolutely continuous measure and an atom at $v=0$. We now consider the full evolution of the recovered population. Recall Eq. \eqref{eq:mild_R}, for every $t>0$, we get that 
\begin{equation}
    \nu_R(t, \dd v)
    =
    r(t,v) \dd v+A_R(t)\delta_0(\dd v),
\end{equation}
where
\begin{equation}
    r(t,v)
    =
    e^{-\varepsilon t}
    \int_{\mathcal I}
    p_R(t,x,v)\nu_R^\init(\dd x)
    +
    \int_0^t e^{-\varepsilon(t-s)}
    \int_{\mathcal I}
    p_R(t-s,x,v)\gamma_{IR}(x)
    \nu_I(s,\dd x)\dd s
\end{equation}
and 
\begin{equation}
    A_R(t)
    =
    e^{-\varepsilon t}
    \int_{\mathcal I}
    a_R(t,x)\nu_R^\init(\dd x)
    +
    \int_0^t e^{-\varepsilon(t-s)}
    \int_{\mathcal I}
    a_R(t-s,x)\gamma_{IR}(x)
    \nu_I(s,\dd x)\dd s,
\end{equation}
both nonnegative. Moreover, since $P_R(t)$ is conservative, $\int_{\mathcal I}p_R(t,x,v)\dd v +a_R(t,x)=1$. Therefore, 
\begin{equation}
    \norm{r(t,\cdot)}_{L^1(\mathcal I)}
    +A_R(t)
    =
    e^{-\varepsilon t}\rho_R^\init
    +
    \int_0^t e^{-\varepsilon(t-s)}
    \langle\nu_I(s),\gamma_{IR}\rangle \dd s
    =
    \rho_R(t)
    \le 1, 
\end{equation}
hence $r(t,\cdot)\in L^1(\mathcal I)$. Finally, the atomic component $A_R$ is strictly positive assuming $\rho_I^\init > 0$. Indeed, the transition-kernel representation \cite[Supplementary Materials]{SanJenKosSpa} for the Wright--Fisher diffusion with one-sided mutation yields $a_R(t,x)>0$ for all $t>0$ and $x \in \mathcal{I}$. Consequently, $A_R(t)>0$ for every $t>0$ because $\int_0^t \langle\nu_I(s),\gamma_{IR}\rangle \dd s>0$. 
\end{proof}

\section{Asymptotic analysis} \label{sec:trends}

In this section, we first perform an analysis of the long-time behavior of the solutions to our hybrid system \eqref{eq:kinetic_measure_system}. Then, we move to a comparison between the global and the local equilibria of our model. 

\subsection{Convergence to equilibrium results} 

Let us define the \emph{Kinetic Reproduction Number} $\mathcal R_{\mathrm{kin}}$ by
\begin{equation}
\label{eq:R_kin_definition}
    \mathcal R_{\mathrm{kin}}
    =
    \int_0^{+\infty}
    \left\langle
        T_I(t)\delta_0,\beta_{SI}
    \right\rangle
    \dd t.
\end{equation}
The Kinetic Reproduction Number admits a probabilistic interpretation. Let $(V_t)_{t \ge 0}$ denote the Jacobi diffusion on $\mathcal I$ generated by the backward operator $Q_I^\dagger/\eta$, with initial condition $V_0=0$. Importantly, this is a conservative diffusion, without killing. Recovery and demographic removal are instead accounted for through the killing rate $q(v)$ \eqref{eq:definitions}. The Feynman--Kac formula provides the following representation of the killed forward semigroup:
\begin{equation}
\label{eq:TI_feynman_kac}
    \langle T_I(t)\nu, \varphi\rangle
    =
    \int_{\mathcal I}
    \mathbb E_v\left[
        \varphi(V_t)
        \exp\left(
            -\int_0^t q(V_s)\dd s
        \right)
    \right]\nu(\dd v),
\end{equation}
for every $\varphi\in C(\mathcal I)$ and $\nu\in\mathcal M(\mathcal I)$, where $\mathbb E_v$ denotes expectation conditional on $V_0=v$. In particular, recalling the definition of $\mathcal R_{\mathrm{kin}}$ and applying Tonelli's theorem, we obtain
\begin{equation}
\label{eq:R_kin_probabilistic}
    \mathcal R_{\mathrm{kin}}
    =
    \mathbb E_0\left[
        \int_0^{+\infty}
        \beta_{SI}(V_t)
        \exp\left(
            -\int_0^t
            \big[\gamma_{IR}(V_s)+\varepsilon\big]
            \dd s
        \right)\dd t
    \right].
\end{equation}
This representation shows that $\mathcal R_{\mathrm{kin}}$ is the expected number of secondary infections generated by a newly infected individual in an otherwise fully susceptible population. Indeed, $(V_t)_{t \ge 0}$ describes the stochastic evolution of the individual's viral load, which determines their instantaneous transmission rate $\beta_{SI}(V_t)$. The exponential factor represents the conditional probability of remaining in the infected compartment up to time $t$, given the viral-load trajectory, accounting for both viral-load-dependent recovery and demographic removal. Thus, the Kinetic Reproduction Number incorporates the entire stochastic evolution of the viral load during the infectious period, rather than relying on a fixed viral-load value. Finally, note that $0 \le \mathcal R_{\mathrm{kin}} \le \norm{\beta_{SI}}_{L^\infty(\mathcal{I})}/\varepsilon < +\infty$. Indeed, since $q(v)\ge \varepsilon$, then $\norm{T_I(t)\nu}_{\mathrm{TV}}
\le e^{-\varepsilon t}\norm{\nu}_{\mathrm{TV}}$. 

Our goal is to completely characterize the asymptotic behavior of our hybrid SIR model in function of the Kinetic Reproduction Number $\mathcal R_{\mathrm{kin}}$. Specifically, in the next three theorems, we will prove: 
\begin{itemize}
    \item the global exponential stability of the disease-free equilibrium when $\mathcal R_{\mathrm{kin}}<1$ (Theorem \ref{thm:global_DFE}); 
    \item the global stability, with sharp algebraic convergence, of the disease-free equilibrium when $\mathcal R_{\mathrm{kin}}=1$ (Theorem \ref{thm:nonconstant_critical}); 
    \item the global exponential stability of a unique endemic equilibrium when $\mathcal R_{\mathrm{kin}}>1$, provided that the initial infectious population is nonzero, otherwise the solution converges toward the disease-free equilibrium exponentially fast (Theorem \ref{thm:nonconstant_endemic_equilibrium}). 
\end{itemize}
To this end, we need a preliminary technical lemma. 

\begin{lemma} \label{lem:positive_semigroup}
Let $T_I^\dagger(t)$ be the backward semigroup generated by $L_I^\dagger=Q_I^\dagger/\eta-q$. For every $\tau>0$, there exists a constant $b_\tau>0$
such that
\begin{equation}
\label{eq:positive_semigroup}
    (T_I^\dagger(\tau)\beta_{SI})(v)
    \ge b_\tau,
    \qquad v\in\mathcal I.
\end{equation}
Moreover, the function
\begin{equation}
\label{eq:h_definition}
    h(v)=
    \int_0^{+\infty}
    (T_I^\dagger(t)\beta_{SI})(v)\;\dd t
\end{equation}
belongs to the domain of $L_I^\dagger$ and satisfies
\begin{equation}
\label{eq:h_properties}
    L_I^\dagger h=-\beta_{SI},
    \qquad
    h(0)=\mathcal R_{\mathrm{kin}}.
\end{equation}
Furthermore, there exist constants $m,M>0$,
depending only on the model parameters, such that
\begin{equation}
\label{eq:h_positive_bounds}
    m\le h(v)\le M,
    \qquad v\in\mathcal I.
\end{equation}
\end{lemma}

\begin{proof}
Since $\beta_{SI}$ is continuous, nonnegative, and not identically zero, there exist a nonempty open interval $J\subset(0,1)$ and a constant $\beta_*>0$ such that $\beta_{SI}(v)\ge\beta_*$ for all $v \in J$. Let $(V_t)_{t\ge0}$ denote the Jacobi diffusion associated with $Q_I^\dagger/\eta$. By the strict positivity of the Jacobi transition density in the interior of $\mathcal I$ \cite{JenSpa}, for every $t>0$ and $v\in\mathcal I$, it holds $\mathbb P_v(V_t\in J)>0$. This property also holds when the process starts at either endpoint, since the Jacobi diffusion enters $(0,1)$ immediately. By the Feynman--Kac representation,
\begin{align} 
    (T_I^\dagger(\tau)\beta_{SI})(v)
    &=
    \mathbb E_v\left[
        \beta_{SI}(V_\tau)
        \exp\left(-\int_0^\tau q(V_s)\dd s\right)
    \right]
    \\
    &\ge
    e^{-\norm{q}_{L^\infty(\mathcal I)}\tau}
    \mathbb E_v[\beta_{SI}(V_\tau)]
    \\
    &\ge
    \beta_*
    e^{-\norm{q}_{L^\infty(\mathcal I)}\tau}
    \mathbb P_v(V_\tau\in J) 
    \\
    &>0.
\end{align}
Since $T_I^\dagger(\tau)$ maps $C(\mathcal I)$ into itself, the function $T_I^\dagger(\tau)\beta_{SI}$ is continuous. By compactness of $\mathcal I$, its minimum is therefore strictly positive, proving Eq. \eqref{eq:positive_semigroup}.

Next, since $q(v)\ge\varepsilon>0$, the semigroup satisfies $\norm{T_I^\dagger(t)\varphi}_{L^\infty(\mathcal I)} \le e^{-\varepsilon t} \norm{\varphi}_{L^\infty(\mathcal I)}$ for every $\varphi\in C(\mathcal I)$. 
For every $T>0$, define
\begin{equation}
    h_T(v)=\int_0^T (T_I^\dagger(t)\beta_{SI})(v) \;\dd t.
\end{equation}
Since $T_I^\dagger$ is strongly continuous on $C(\mathcal I)$, we have $h_T\in C(\mathcal I)$. Moreover, for every $S>T$, $\norm{h_S-h_T}_{L^\infty(\mathcal I)} \le e^{-\varepsilon T}\norm{\beta_{SI}}_{L^\infty(\mathcal I)}/\varepsilon$. Thus, $h_T \to h$ \eqref{eq:h_definition} in $C(\mathcal{I})$ as $T \to +\infty$. In particular, $h\in C(\mathcal I)$ and $0\le h(v)\le \norm{\beta_{SI}}_{L^\infty(\mathcal I)}/\varepsilon$. Furthermore, since $(T_I^\dagger(t)\beta_{SI})(v)>0$ for every $t>0$ and $v\in\mathcal I$, we have $h(v)>0$ for every $v\in\mathcal I$. Since $h$ is continuous and $\mathcal I$ is compact, Eq. \eqref{eq:h_positive_bounds} holds. 

It remains to establish Eq. \eqref{eq:h_properties}. From the definition of the Kinetic Reproduction Number, $h(0)=\mathcal R_{\mathrm{kin}}$. Moreover, by standard properties of strongly continuous semigroups \cite{EngNae}, for every $T>0$, $h_T$ belongs to the domain of $L_I^\dagger$ and $L_I^\dagger h_T=T_I^\dagger(T)\beta_{SI}-\beta_{SI}$. As $T\to+\infty$, the exponential bound for $T_I^\dagger$ implies that $L_I^\dagger h_T \to -\beta_{SI}$ in $C(\mathcal{I})$. Since $L_I^\dagger$ is a closed operator, we conclude that $h$ belongs to the domain of $L_I^\dagger$, implying that $L_I^\dagger h =-\beta_{SI}$ because $h_T \to h$. 
\end{proof}

We are now ready to completely characterize the asymptotic behavior of our hybrid SIR model in function of the Kinetic Reproduction Number $\mathcal R_{\mathrm{kin}}$. 

\begin{theorem}\label{thm:global_DFE}
Under the hypothesis of Theorem \ref{teo:wellposedness_kinetic}, if $\mathcal R_{\mathrm{kin}}<1$, then the disease-free equilibrium $\mathbf{X}^\infty_0  =(1, 0, 0)$ of system \eqref{eq:kinetic_measure_system} is globally exponentially stable. More precisely, there exist constants $C,\kappa>0$, depending only on the model parameters, such that
\begin{equation} \label{eq:DFE_exponential_convergence}
    \norm{\mathbf X(t)-\mathbf{X}^\infty_0}_{\mathcal X}
    \le
    C e^{-\kappa t}
    \norm{\mathbf X^\init-\mathbf{X}^\infty_0}_{\mathcal X},
    \qquad t \in \mathbb{R}_+.
\end{equation}
\end{theorem}

\begin{proof}
Consider the infectious population and recall the function $h$ defined in Eq. \eqref{eq:h_definition}. Define the functional
\begin{equation}
\label{eq:DFE_Lyapunov}
    W(t)=\langle\nu_I(t),h\rangle.
\end{equation}
By Lemma \ref{lem:positive_semigroup},
\begin{equation}
\label{eq:DFE_Lyapunov_equivalence}
    m\norm{\nu_I(t)}_{\mathrm{TV}}
    \le W(t)
    \le M\norm{\nu_I(t)}_{\mathrm{TV}}.
\end{equation}
Moreover, Eq. \eqref{eq:h_properties} implies
\begin{align}
    \frac{\dd}{\dd t}W(t)
    &=
    \langle\nu_I(t),L_I^\dagger h\rangle
    +\rho_S(t)
    \langle\nu_I(t),\beta_{SI}\rangle h(0)
    \\
    &=
    -\big(1-\rho_S(t)\mathcal R_{\mathrm{kin}}\big)B(t).
\end{align}
Since $\rho_S(t)\le1$ and $\mathcal R_{\mathrm{kin}}<1$, we obtain
\begin{equation}
\label{eq:DFE_W_monotonicity}
    \frac{\dd}{\dd t}W(t)
    \le
    -(1-\mathcal R_{\mathrm{kin}})B(t)
    \le0.
\end{equation}
In particular, $W$ is nonincreasing. Fix $\tau>0$, by Lemma \ref{lem:positive_semigroup}, for every $t\ge\tau$, the mild formulation \eqref{eq:mild_I} and positivity yield
\begin{align}
    B(t)
    &\ge
    \langle T_I(\tau)\nu_I(t-\tau),
    \beta_{SI}\rangle
    \\
    &=
    \langle\nu_I(t-\tau),
    T_I^\dagger(\tau)\beta_{SI}\rangle
    \\
    &\ge
    b_\tau\norm{\nu_I(t-\tau)}_{\mathrm{TV}}
    \\
    &\ge
    \frac{b_\tau}{M}W(t-\tau)
    \\
    &\ge
    \frac{b_\tau}{M}W(t), \label{eq:return}
\end{align}
where the last inequality follows from the monotonicity of $W$. Combining this estimate with Eq. \eqref{eq:DFE_W_monotonicity}, we obtain
\begin{equation}
    \frac{\dd}{\dd t}W(t)
    \le
    -\kappa_0 W(t),
    \qquad t\ge\tau,
\end{equation}
where $\kappa_0 =(1-\mathcal R_{\mathrm{kin}})b_\tau/M>0$. Gronwall's inequality gives
\begin{equation}
    W(t)
    \le
    W(\tau)e^{-\kappa_0(t-\tau)},
    \qquad t\ge\tau.
\end{equation}
Since $W$ is nonincreasing, $W(\tau)\le W(0)$. Set $\kappa  =\min\left\{\kappa_0,\varepsilon/2 \right\}>0$. 
Then, for every $t\ge\tau$,
\begin{equation}
    W(t)
    \le
    e^{\kappa\tau}e^{-\kappa t}W(0).
\end{equation}
The same estimate holds for $0\le t\le\tau$, because $W(t)\le W(0)$ and
$e^{\kappa\tau}e^{-\kappa t}\ge1$. Therefore,
\begin{equation}
\label{eq:W_0}
    W(t)
    \le
    e^{\kappa\tau}e^{-\kappa t}W(0),
    \qquad t\in\mathbb R_+.
\end{equation}
Using Eqs. \eqref{eq:DFE_Lyapunov_equivalence} and \eqref{eq:W_0}, we conclude that
\begin{equation}
\label{eq:DFE_infected_decay}
    \norm{\nu_I(t)}_{\mathrm{TV}}
    \le
    C_Ie^{-\kappa t}
    \norm{\nu_I^\init}_{\mathrm{TV}},
    \qquad t\in\mathbb R_+,
\end{equation}
where $C_I=\frac{M}{m}e^{\kappa\tau}$. Notice that both $\kappa$ and $C_I$ depend only on the model parameters.

Consider now the recovered population. By Eq. \eqref{eq:mild_R} and the contractivity of $T_R(t)=e^{-\varepsilon t}P_R(t)$,
\begin{align}
    \norm{\nu_R(t)}_{\mathrm{TV}}
    \le
    e^{-\varepsilon t}
    \norm{\nu_R^\init}_{\mathrm{TV}}
    +
    \norm{\gamma_{IR}}_{L^\infty(\mathcal I)}
    \int_0^t
    e^{-\varepsilon(t-s)}
    \norm{\nu_I(s)}_{\mathrm{TV}}
    \;\dd s.
\end{align}
Using Eq. \eqref{eq:DFE_infected_decay} and the fact that $\kappa<\varepsilon$,
we obtain
\begin{align}
    \norm{\nu_R(t)}_{\mathrm{TV}}
    \le
    e^{-\varepsilon t}
    \norm{\nu_R^\init}_{\mathrm{TV}}
    +
    \frac{
        \norm{\gamma_{IR}}_{L^\infty(\mathcal I)}C_I
    }{\varepsilon-\kappa}
    e^{-\kappa t}
    \norm{\nu_I^\init}_{\mathrm{TV}}.
\end{align}
Hence, for some constant $C_R>0$, depending only on the model parameters,
\begin{equation}
\label{eq:DFE_recovered_decay}
    \norm{\nu_R(t)}_{\mathrm{TV}}
    \le
    C_Re^{-\kappa t}
    \left(
        \norm{\nu_I^\init}_{\mathrm{TV}}
        +\norm{\nu_R^\init}_{\mathrm{TV}}
    \right).
\end{equation}

Finally, conservation of the total population and nonnegativity imply $1-\rho_S(t)
=\norm{\nu_I(t)}_{\mathrm{TV}}+\norm{\nu_R(t)}_{\mathrm{TV}}$. Therefore, $\norm{\mathbf X(t)-\mathbf X^\infty_0}_{\mathcal X}  =2\left(\norm{\nu_I(t)}_{\mathrm{TV}} +\norm{\nu_R(t)}_{\mathrm{TV}}\right)$. Combining Eqs. \eqref{eq:DFE_infected_decay} and \eqref{eq:DFE_recovered_decay}, we get Eq. \eqref{eq:DFE_exponential_convergence}. 
\end{proof}

\begin{theorem}
\label{thm:nonconstant_critical}
Under the hypotheses of Theorem \ref{teo:wellposedness_kinetic}, if $\mathcal R_{\mathrm{kin}}=1$, then the disease-free equilibrium $\mathbf X^\infty_0=(1,0,0)$ of system \eqref{eq:kinetic_measure_system} is globally asymptotically stable. More precisely, there exists a constant $C>0$,
depending only on the model parameters, such that
\begin{equation}
\label{eq:critical_upper_rate}
    \norm{\mathbf X(t)-\mathbf X^\infty_0}_{\mathcal X}
    \le \frac{C}{1+t},
    \qquad t\in \mathbb{R}_+.
\end{equation}
Moreover, if $\rho_I^\init>0$, there exists a constant
$c(\mathbf X^\init)>0$ such that
\begin{equation}
\label{eq:critical_lower_rate}
    \norm{\mathbf X(t)-\mathbf X^\infty_0}_{\mathcal X}
    \ge
    \frac{c(\mathbf X^\init)}{1+t},
    \qquad t\in \mathbb{R}_+.
\end{equation}
Thus, for every initial condition with a nonzero infectious
population, convergence to the disease-free equilibrium
occurs at the algebraic rate $t^{-1}$. If $\rho_I^\init=0$, convergence is instead exponential.
\end{theorem}

\begin{proof}
If $\rho_I^\init=0$, then $\frac{\dd}{\dd t} \rho_S(t)=\varepsilon (1-\rho_S(t))$ and $\frac{\dd}{\dd t} \rho_R(t)=-\varepsilon \rho_R(t)$, while $\rho_I(t)=0$ for all $t \in \mathbb{R}_+$. Hence, the solution converges exponentially fast toward $\mathbf{X}^\infty_0$. We divide the rest of the proof into three steps. 

\medskip

\textbf{Step 1: Algebraic upper bound.} Recall Lemma \ref{lem:positive_semigroup} and consider the functional $W(t)=\langle\nu_I(t),h\rangle$. Following the proof of Theorem \ref{thm:global_DFE}, we get 
\begin{align} 
    \frac{\dd}{\dd t}W(t)
    &=
    \langle\nu_I(t),L_I^\dagger h\rangle
    +
    \rho_S(t)B(t)h(0)
    \\
    &=
    -(1-\rho_S(t))B(t).
    \label{eq:critical_W_derivative}
\end{align}
In particular, $W$ is nonincreasing, implying that we get again (recall Eq. \eqref{eq:return}) 
\begin{equation}
\label{eq:critical_B_lower}
    B(t)\ge\frac{b_\tau}{M}W(t),
    \qquad t\ge\tau.
\end{equation}

Let us start from the infectious population. By conservation of the total population and Eq. \eqref{eq:DFE_Lyapunov_equivalence},
\begin{equation}
    1-\rho_S(t)
    =
    \rho_I(t)+\rho_R(t)
    \ge\rho_I(t)
    \ge\frac{W(t)}{M}.
\end{equation}
Combining this inequality with Eqs. \eqref{eq:critical_W_derivative}
and \eqref{eq:critical_B_lower}, we obtain 
\begin{equation}
\label{eq:critical_W_quadratic_upper}
    \frac{\dd}{\dd t}W(t)
    \le
    -\frac{b_\tau}{M^2}W(t)^2,
    \qquad t\ge\tau.
\end{equation}
Integrating the corresponding differential inequality yields
\begin{equation}
\label{eq:critical_W_upper}
    W(t)
    \le
    \frac{W(\tau)}
    {1+\frac{b_\tau}{M^2}W(\tau)(t-\tau)},
    \qquad t\ge\tau.
\end{equation}
Since $W(t)\le M$ for all $t\in \mathbb{R}_+$, there exists a constant $C_W>0$, depending only on the model parameters, such that $W(t)\le\frac{C_W}{1+t}$ for all $t \in \mathbb{R}_+$. Consequently, Eq. \eqref{eq:DFE_Lyapunov_equivalence} implies
\begin{equation}
\label{eq:critical_I_upper}
    \rho_I(t)
    \le\frac{C_W}{m(1+t)},
    \qquad t\in\mathbb{R}_+.
\end{equation}

Consider now the recovered population. By its mild formulation,
\begin{align}
    \rho_R(t)
    &\le
    e^{-\varepsilon t}\rho_R^\init
    +
    \norm{\gamma_{IR}}_{L^\infty(\mathcal I)}
    \int_0^t
    e^{-\varepsilon(t-s)}\rho_I(s)\dd s
    \nonumber\\
    &\le
    e^{-\varepsilon t}\rho_R^\init
    +
    \frac{C_W
    \norm{\gamma_{IR}}_{L^\infty(\mathcal I)}}{m}
    \int_0^t
    \frac{e^{-\varepsilon(t-s)}}{1+s}\dd s.
\end{align}
Since there exists $C_\varepsilon>0$ such that $\int_0^t \frac{e^{-\varepsilon(t-s)}}{1+s}\dd s \le \frac{C_\varepsilon}{1+t}$, we get
\begin{equation}
\label{eq:critical_R_upper}
    \rho_R(t)\le\frac{C_R}{1+t},
    \qquad t\in \mathbb{R}_+, 
\end{equation}
for some $C_R>0$. 

Finally, conservation of the total population
and nonnegativity yield $\norm{\mathbf X(t)-\mathbf X^\infty_0}_{\mathcal X}
=2\big(\rho_I(t)+\rho_R(t)\big)$. Hence, the upper bound \eqref{eq:critical_upper_rate} follows from Eqs. \eqref{eq:critical_I_upper}
and \eqref{eq:critical_R_upper}. 

\medskip

\textbf{Step 2: Sharpness of the algebraic rate.} We now prove that the decay rate obtained in \textbf{Step 1} cannot be improved when $\rho_I^\init>0$. By Eq. \eqref{eq:critical_W_derivative},
\begin{equation}
\label{eq:critical_log_derivative}
    \frac{1}{W(t)} \frac{\dd}{\dd t} W(t)
    =
    -(1-\rho_S(t))\frac{B(t)}{W(t)}.
\end{equation}
Since $0\le\frac{B(t)}{W(t)} \le \frac{\norm{\beta_{SI}}_{L^\infty(\mathcal I)}}{m}$ and $\rho_S(t)\to1$, we conclude that
\begin{equation}
\label{eq:critical_log_derivative_limit}
    \lim_{t\to+\infty}
    \frac{1}{W(t)} \frac{\dd}{\dd t} W(t)=0.
\end{equation}
In particular, there exists $T>0$ such that
\begin{equation}
\label{eq:critical_W_slow_decay}
    \frac{\dd}{\dd t} W(t)\ge-\frac{\varepsilon}{2}W(t),
    \qquad t\ge T.
\end{equation}
Therefore, for every $T\le s\le t$,
\begin{equation}
\label{eq:critical_W_comparison}
    W(s)
    \le
    e^{\frac{\varepsilon}{2}(t-s)}W(t) \qquad \text{and} \qquad W(t)\ge
    e^{-\frac{\varepsilon}{2}(t-T)}W(T).
\end{equation}

Using Eq. \eqref{eq:critical_W_comparison} and the mild formulation of the recovered equation \eqref{eq:mild_R}, for $t\ge T$ we obtain
\begin{align}
    \rho_R(t)
    &\le
    e^{-\varepsilon(t-T)}\rho_R(T)
    +
    \frac{\norm{\gamma_{IR}}_{L^\infty(\mathcal I)}}{m}
    \int_T^t
    e^{-\varepsilon(t-s)}W(s)\dd s
    \\
    &\le
    e^{-\varepsilon(t-T)}\rho_R(T)
    +
    \frac{\norm{\gamma_{IR}}_{L^\infty(\mathcal I)}}{m}
    W(t)
    \int_T^t
    e^{-\frac{\varepsilon}{2}(t-s)}\dd s
    \\
    &\le
    e^{-\varepsilon(t-T)}\rho_R(T)
    +
    \frac{2\norm{\gamma_{IR}}_{L^\infty(\mathcal I)}}
    {\varepsilon m}W(t).
\end{align}
Moreover, Eq. \eqref{eq:critical_W_comparison} implies that $e^{-\varepsilon(t-T)}\rho_R(T) \le\frac{\rho_R(T)}{W(T)}W(t)$. Consequently, there exists a constant $C_1(\mathbf X^\init)>0$, depending on the initial conditions, such that
\begin{equation}
\label{eq:critical_R_W_comparison}
    \rho_R(t)\le C_1(\mathbf X^\init)W(t),
    \qquad t\ge T.
\end{equation}

Recalling Eq. \eqref{eq:DFE_Lyapunov_equivalence}, together with Eq. \eqref{eq:critical_R_W_comparison}, we obtain
\begin{equation}
\label{eq:critical_S_W_comparison}
    1-\rho_S(t)
    =
    \rho_I(t)+\rho_R(t)
    \le
    \left(\frac{1}{m}+C_1\right)W(t),
    \qquad t\ge T.
\end{equation}
Furthermore, $B(t) \le \frac{\norm{\beta_{SI}}_{L^\infty(\mathcal I)}}{m}
W(t)$. Combining these inequalities with
Eq. \eqref{eq:critical_W_derivative},
we obtain
\begin{equation}
\label{eq:critical_W_quadratic_lower}
    \frac{\dd}{\dd t} W(t) \ge-C_2W(t)^2,
    \qquad t\ge T,
\end{equation}
where $C_2=\frac{\norm{\beta_{SI}}_{L^\infty(\mathcal I)}}{m}     \left(\frac{1}{m}+C_1\right)$. Integrating Eq. \eqref{eq:critical_W_quadratic_lower} gives
\begin{equation}
\label{eq:critical_W_lower}
    W(t)
    \ge
    \frac{W(T)}
    {1+C_2W(T)(t-T)},
    \qquad t\ge T.
\end{equation}
Eq. \eqref{eq:critical_W_lower}, together with the fact that $W$ is continuous and strictly positive on $[0,T]$, implies that there exists a constant $c(\mathbf X^\init)>0$ such that
\begin{equation}
\label{eq:critical_W_algebraic_lower}
    W(t)\ge
    \frac{c(\mathbf X^\init)}{1+t},
    \qquad t\in \mathbb{R}_+.
\end{equation}
Finally, by Eq. \eqref{eq:DFE_Lyapunov_equivalence}, $\rho_I(t)\ge\frac{W(t)}{M}$. 
Therefore,
\begin{align}
    \norm{\mathbf X(t)-\mathbf X^\infty_0}_{\mathcal X}
    &=
    2\big(\rho_I(t)+\rho_R(t)\big)
    \nonumber\\
    &\ge
    2\rho_I(t)
    \nonumber\\
    &\ge
    \frac{2c(\mathbf X^\init)}{M(1+t)}.
\end{align}
This proves the lower bound \eqref{eq:critical_lower_rate}.

\medskip

\textbf{Step 3: Lyapunov stability.} It remains to show that the disease-free equilibrium is stable, in addition to being globally attractive. Since $W$ is nonincreasing, Eq. \eqref{eq:DFE_Lyapunov_equivalence} implies that
\begin{equation}
    \rho_I(t)
    \le
    \frac{W(t)}{m}
    \le
    \frac{W(0)}{m}
    \le
    \frac{M}{m}\rho_I^\init,
    \qquad t\in \mathbb{R}_+.
\end{equation}
Moreover, the recovered equation \eqref{eq:mild_R} gives
\begin{align}
    \rho_R(t)
    &\le
    e^{-\varepsilon t}\rho_R^\init
    +
    \norm{\gamma_{IR}}_{L^\infty(\mathcal I)}
    \int_0^t
    e^{-\varepsilon(t-s)}\rho_I(s)\dd s
    \nonumber\\
    &\le
    \rho_R^\init
    +
    \frac{M\norm{\gamma_{IR}}_{L^\infty(\mathcal I)}}
    {\varepsilon m}\rho_I^\init.
\end{align}
Consequently, there exists $C_3>0$, depending only on the model parameters,
such that
\begin{equation}
    \norm{\mathbf X(t)-\mathbf X^\infty_0}_{\mathcal X}
    \le
    C_3
    \norm{\mathbf X^\init-\mathbf X^\infty_0}_{\mathcal X},
    \qquad t\in \mathbb{R}_+.
\end{equation}
This proves Lyapunov stability.
\end{proof}

\begin{theorem} \label{thm:nonconstant_endemic_equilibrium}
Under the hypotheses of Theorem \ref{teo:wellposedness_kinetic}, system \eqref{eq:kinetic_measure_system} admits an endemic equilibrium $\mathbf{X}^\infty=(\rho_S^\infty, \nu_I^\infty, \nu_R^\infty)$ if and only if $\mathcal R_{\mathrm{kin}}>1$. When it exists, this equilibrium is unique, is given by
\begin{align} 
\rho_S^\infty
&=
\frac{1}{\mathcal R_{\mathrm{kin}}}, \label{eq:nonconstant_endemic_equilibrium_S}
\\
\displaystyle
\nu_I^\infty
&=
\varepsilon 
\left(1-\frac{1}{\mathcal R_{\mathrm{kin}}}\right) \int_0^{+\infty}T_I(t)\delta_0\;\dd t, \label{eq:nonconstant_endemic_equilibrium_I}
\\
\displaystyle
\nu_R^\infty
&=
\int_0^{+\infty}
e^{-\varepsilon t}P_R(t)
\big(\gamma_{IR}\nu_I^\infty\big)\dd t, \label{eq:nonconstant_endemic_equilibrium_R}
\end{align}
and any solution starting from a nonzero infectious population converges exponentially fast toward it. More precisely, there exist constants $\kappa>0$ depending only on the model parameters and $C(\mathbf{X}^\init)>0$ such that
\begin{equation} \label{eq:EE_exponential_convergence}
    \norm{\mathbf X(t)-\mathbf{X}^\infty}_{\mathcal X}
    \le
    C(\mathbf{X}^\init) e^{-\kappa t},
    \qquad t \in \mathbb{R}_+.
\end{equation}
If the initial population has not infectious agents, then the solution converges exponentially fast toward the disease-free equilibrium $\mathbf{X}^\infty_0  =(1, 0, 0)$. 
\end{theorem}

\begin{proof}
If $\rho_I^\init=0$, then $\frac{\dd}{\dd t} \rho_S(t)=\varepsilon (1-\rho_S(t))$ and $\frac{\dd}{\dd t} \rho_R(t)=-\varepsilon \rho_R(t)$, while $\rho_I(t)=0$ for all $t \in \mathbb{R}_+$. Hence, the solution converges exponentially fast toward $\mathbf{X}^\infty_0$. We divide the rest of the proof into three steps. 

\medskip 

\textbf{Step 1: Existence and uniqueness of the endemic equilibrium.} Consider a nonnegative stationary solution and define 
\begin{equation}
    B^\infty
    =
    \langle \nu_I^\infty, \beta_{SI}\rangle,
    \qquad
    A^\infty
    =
    \rho_S^\infty B^\infty.
\end{equation}
The stationary infected equation reads
\begin{equation}
\label{eq:nonconstant_stationary_infected}
    \underbrace{
    \big[\gamma_{IR}(v)+\varepsilon\big]\nu_I^\infty
    -\frac{1}{\eta}Q_I\nu_I^\infty
    }_{-L_I\nu_I^\infty}
    =
    A^\infty\delta_0.
\end{equation}
Since $T_I(t)$ is positive and satisfies $\norm{T_I(t)\nu}_{\mathrm{TV}}
\le e^{-\varepsilon t}\norm{\nu}_{\mathrm{TV}}$, the measure
\begin{equation}
    H_I=\int_0^{+\infty}T_I(t)\delta_0\;\dd t
\end{equation}
is well-defined and finite. Moreover, for every admissible test function $\varphi$,
\begin{equation}
    \langle H_I, L_I^\dagger \varphi\rangle
    =
    \int_0^{+\infty}
    \frac{\dd}{\dd t}
    \langle T_I(t)\delta_0,\varphi\rangle\dd t
    =-\varphi(0),
\end{equation}
where the boundary term at infinity vanishes by exponential decay. Hence, $-L_I H_I=\delta_0$ and, from Eq. \eqref{eq:nonconstant_stationary_infected}, 
\begin{equation}
\label{eq:nonconstant_infected_resolvent}
    \nu_I^\infty=A^\infty H_I.
\end{equation}
Note that the solution of the stationary infected equation is unique for each prescribed $A^\infty$. Indeed, if $\nu_{I,1}^\infty$ and $\nu_{I,2}^\infty$
are two solutions corresponding to the same $A^\infty$, their difference
$\omega=\nu_{I,1}^\infty-\nu_{I,2}^\infty$ satisfies $L_I\omega=0$.
Consequently, $T_I(t)\omega=\omega$ for all $t\geq0$. The exponential decay of $T_I(t)$ then implies $\omega=0$.

If $B^\infty=0$, then $A^\infty=0$ and $\nu_I^\infty=0$. The stationary susceptible equation associated with system \eqref{eq:kinetic_measure_system} then yields $\rho_S^\infty=1$, while the stationary recovered equation gives $\nu_R^\infty=0$ (both of them are made explicit below). Thus, the only equilibrium with $B^\infty=0$ is the disease-free equilibrium. 

Suppose now that $B^\infty>0$. Taking the $\beta_{SI}$-weighted moment of Eq.
\eqref{eq:nonconstant_infected_resolvent}, we obtain
\begin{equation}
    B^\infty
    =
    \rho_S^\infty B^\infty
    \int_{\mathcal I}\beta_{SI}(v)H_I(\dd v)
    =
    \rho_S^\infty B^\infty
    \mathcal R_{\mathrm{kin}},
\end{equation}
hence
\begin{equation}
    \rho_S^\infty
    =
    \frac{1}{\mathcal R_{\mathrm{kin}}}.
\end{equation}
Since $B^\infty>0$ and $\nu_I^\infty\neq0$, the total population constraint implies $\rho_S^\infty<1$. Therefore, $\mathcal R_{\mathrm{kin}}>1$, and
Eq. \eqref{eq:nonconstant_endemic_equilibrium_S} follows.

The stationary susceptible equation gives
\begin{equation}
    A^\infty
    =
    \varepsilon(1-\rho_S^\infty)
    =
    \varepsilon
    \left(1-\frac{1}{\mathcal R_{\mathrm{kin}}}\right).
\end{equation}
Substituting this into Eq. \eqref{eq:nonconstant_infected_resolvent} yields Eq. \eqref{eq:nonconstant_endemic_equilibrium_I}.

Finally, the stationary recovered equation reads
\begin{equation}
    \left(
        \varepsilon-\frac{Q_R}{\eta}
    \right)\nu_R^\infty
    =
    \gamma_{IR}\nu_I^\infty,
\end{equation}
which can be solved by the same semigroup argument used for the infected population. In particular,
\begin{equation}
    \nu_R^\infty
    =
    \int_0^{+\infty}
    T_R(t)\big(\gamma_{IR}\nu_I^\infty\big)
    \;\dd t,
\end{equation}
where $T_R(t)=e^{-\varepsilon t}P_R(t)$.
This leads to Eq. \eqref{eq:nonconstant_endemic_equilibrium_R}.

Conversely, suppose that $\mathcal R_{\mathrm{kin}}>1$. The expressions derived above define nonnegative equilibrium measures, with a strictly positive infected
component. By construction, they satisfy the stationary infected and recovered equations, while the susceptible component satisfies the corresponding balance equation. Moreover, summing the stationary equations yields
\begin{equation}
    \rho_S^\infty
    +\nu_I^\infty(\mathcal I)
    +\nu_R^\infty(\mathcal I)=1.
\end{equation}
Therefore, the constructed state is an admissible endemic equilibrium. Its uniqueness follows from the fact that the susceptible mass and the infected incidence $A^\infty$ are uniquely determined by $\mathcal R_{\mathrm{kin}}$, while the remaining equilibrium measures are uniquely determined by the corresponding resolvent operators.

\medskip 

\textbf{Step 2: Local exponential stability of the endemic equilibrium.} Consider a nonnegative solution $\mathbf{X}(t)=(\rho_S(t), \nu_I(t), \nu_R(t))$ with unit total population
and introduce the perturbations
\begin{equation} \label{eq:perturbations}
    s(t)=\rho_S(t)-\rho_S^\infty,
    \quad
    \xi(t)=\nu_I(t)-\nu_I^\infty,
    \quad
    \zeta(t)=\nu_R(t)-\nu_R^\infty.
\end{equation}
Moreover, define the perturbation of the incidence by
\begin{align}
    j(t)
    &=
    \rho_S(t)\langle\nu_I(t),\beta_{SI}\rangle-A^\infty \\ 
    &=B^\infty s(t)
    +\rho_S^\infty\langle\xi(t),\beta_{SI}\rangle
    +s(t)\langle\xi(t),\beta_{SI}\rangle. \label{eq:EE_incidence_perturbation}
\end{align}
Subtracting the stationary equations from the evolution
equations, we obtain
\begin{equation} \label{eq:EE_susceptible_perturbation}
    \frac{\dd}{\dd t}s(t)=-\varepsilon s(t)-j(t),
\end{equation}
and, in mild form,
\begin{equation} \label{eq:EE_infected_perturbation}
    \xi(t)
    =
    T_I(t)\xi^\init
    +
    \int_0^t j(u)T_I(t-u)\delta_0 \dd u
\end{equation}
and 
\begin{equation} \label{eq:EE_recovered_perturbation}
    \zeta(t)
    =
    T_R(t)\zeta^\init
    +
    \int_0^t
    T_R(t-u)\big(\gamma_{IR}\xi(u)\big) \dd u. 
\end{equation}

\smallskip 

\textbf{Step 2a: Exponential stability of the susceptible--infected subsystem.} Solving Eq. \eqref{eq:EE_susceptible_perturbation} and testing Eq. \eqref{eq:EE_infected_perturbation} against $\beta_{SI}$ yield
\begin{equation} \label{eq:EE_s_integral}
    s(t)
    =
    e^{-\varepsilon t}s^\init
    -
    \int_0^t e^{-\varepsilon(t-u)}j(u)\dd u
\end{equation}
and 
\begin{equation} \label{eq:EE_beta_xi}
    \langle\xi(t),\beta_{SI}\rangle
    =
    \langle T_I(t)\xi^\init, \beta_{SI}\rangle+\int_0^t \langle T_I(t-u)\delta_0, \beta_{SI}\rangle j(u)\dd u. 
\end{equation}
Substituting Eqs. \eqref{eq:EE_s_integral} and \eqref{eq:EE_beta_xi} into Eq.
\eqref{eq:EE_incidence_perturbation}, we obtain the scalar nonlinear Volterra equation
\begin{equation} \label{eq:EE_Volterra}
    j(t)=f(t)+(\ell*j)(t)+n(t),
\end{equation}
where $*$ denotes convolution on $\mathbb R_+$ and
\begin{align}
    f(t)
    &=
    B^\infty e^{-\varepsilon t}s^\init
    +\rho_S^\infty \langle T_I(t)\xi^\init, \beta_{SI}\rangle,\\
    \ell(t)
    &=
    \rho_S^\infty \langle T_I(t)\delta_0, \beta_{SI}\rangle-B^\infty e^{-\varepsilon t},\\
    n(t)
    &=
    s(t)\langle \xi(t), \beta_{SI}\rangle.
\end{align}
Notice that $n$ is quadratic in the perturbations.

We now analyze the linear part of Eq. \eqref{eq:EE_Volterra}. For
$\operatorname{Re}z>-\varepsilon$, define
\begin{equation}
    K(z)=\int_0^{+\infty}e^{-zt}\langle T_I(t)\delta_0, \beta_{SI}\rangle \;\dd t,
\end{equation}
which satisfies, for $\operatorname{Re}z \ge 0$, $|K(z)| \le K(0) =\mathcal R_{\mathrm{kin}}$. The Laplace transform of $\ell$ is
\begin{equation}
    \widehat\ell(z)
    =
    \rho_S^\infty K(z)
    -\frac{B^\infty}{z+\varepsilon}.
\end{equation}
Consequently, 
\begin{equation} \label{eq:EE_characteristic}
    D(z)
    =
    1-\widehat\ell(z)
    =
    1-\frac{K(z)}{\mathcal R_{\mathrm{kin}}}
    +\frac{B^\infty}{z+\varepsilon}.
\end{equation}
Note that, for every $z$ with $\operatorname{Re}z\ge0$, it holds $\operatorname{Re} \left(1-K(z)/\mathcal R_{\mathrm{kin}}\right)\ge 0$. Moreover, $\operatorname{Re} \left(B^\infty/(z+\varepsilon)\right) =B^\infty (\operatorname{Re}z+\varepsilon)/|z+\varepsilon|^2>0$. Therefore, $\operatorname{Re}D(z)>0$ for all $z$ such that $\operatorname{Re}z\ge0$. In particular, the characteristic equation $D(z)=0$ has no roots in the closed right half-plane. Since $\langle T_I(t)\delta_0, \beta_{SI}\rangle \le \norm{\beta_{SI}}_{L^\infty(\mathcal{I})}e^{-\varepsilon t}$, $\ell$ has an exponential moment of every order smaller than $\varepsilon$ and $D$ is analytic on $\{\operatorname{Re}z>-\varepsilon\}$. Furthermore, $D(z)\to1$ as $|\operatorname{Im}z|\to+\infty$, uniformly when $\operatorname{Re}z$ belongs to a compact subinterval of $(-\varepsilon,+\infty)$. Since $\operatorname{Re}D(z)>0$ for all $z$, a standard compactness and continuity argument yields $\kappa\in(0,\varepsilon)$ such that 
\begin{equation} \label{eq:EE_spectral_gap}
    D(z)\neq0 \qquad \text{for all } \operatorname{Re}z\ge - \kappa. 
\end{equation}
Since $\ell\in L^1_{\mathrm{loc}}(\mathbb{R}_+)$, standard Volterra theory \cite{GriLonSta} guarantees the existence of a unique resolvent kernel $r\in L^1_{\mathrm{loc}}(\mathbb{R}_+)$ satisfying $r(t)=\ell(t)+(\ell*r)(t)$. Consequently, the nonlinear Volterra equation \eqref{eq:EE_Volterra} can be equivalently written as
\begin{equation} \label{eq:EE_Volterra_resolvent}
    j(t)=f(t)+n(t)+\big(r*(f+n)\big)(t).
\end{equation}
The weighted Paley--Wiener Theorem for Volterra equations (see \cite[Theorem 4.1]{GriLonSta} and \cite[Corollary 4.2]{GriLonSta}), together with the exponential integrability of $\ell$ and the spectral condition \eqref{eq:EE_spectral_gap}, implies that
\begin{equation} \label{eq:EE_resolvent_integrability}
    \int_0^{+\infty}
    e^{\kappa t}|r(t)|\;\dd t<+\infty.
\end{equation}
This estimate will allow us to control the convolution term in exponentially weighted norms.

We now move to the nonlinear term. Let
\begin{equation}
    U_0=|s^\init|+\norm{\xi^\init}_{\mathrm{TV}}
\end{equation}
and, for $T \ge 0$, set
\begin{equation}
    M_T=\sup_{t \in [0, T]}e^{\kappa t}|j(t)|.
\end{equation}
From Eqs. \eqref{eq:EE_s_integral} and \eqref{eq:EE_infected_perturbation}, using the exponential contractivity of $T_I$, we obtain, for $0\le t\le T$,
\begin{align}
    |s(t)|
    &\le
    e^{-\kappa t}
    \left(
        |s^\init|
        +\frac{M_T}{\varepsilon-\kappa}
    \right),
    \label{eq:EE_s_estimate}\\
    \norm{\xi(t)}_{\mathrm{TV}}
    &\le
    e^{-\kappa t}
    \left(
        \norm{\xi^\init}_{\mathrm{TV}}
        +\frac{M_T}{\varepsilon-\kappa}
    \right).
    \label{eq:EE_xi_estimate}
\end{align}
Consequently, there exists $C_1>0$,depending only on the model parameters, such that
\begin{equation} \label{eq:EE_nonlinear_estimate}
    \sup_{t \in [0,T]}e^{\kappa t}|n(t)|
    \le
    C_1(U_0+M_T)^2.
\end{equation}
Moreover, the definition of $f$ and the exponential contractivity of $T_I$ yield
$\sup_{t\in[0,T]}e^{\kappa t}|f(t)|\le C_fU_0$, where $C_f=\max\{B^\infty, \rho_S^\infty \norm{\beta_{SI}}_{L^\infty(\mathcal{I})}\}$. By Eq. \eqref{eq:EE_resolvent_integrability}, convolution with $r$ is bounded in the exponentially weighted supremum norm associated with the definition of $M_T$. Thus, applying these estimates and Eq. \eqref{eq:EE_nonlinear_estimate} to
Eq. \eqref{eq:EE_Volterra_resolvent}, we obtain \begin{equation} \label{eq:EE_bootstrap}
    M_T
    \le
    C_2U_0+C_3(U_0+M_T)^2,
\end{equation}
for suitable constants $C_2,C_3>0$ independent of $T$. Since $j$ is continuous, the function $T\mapsto M_T$ is continuous. Moreover, $M_0=|j(0)|\le C_fU_0+\mathcal{O}(U_0^2)$. Choosing $C_4=2C_2$, suppose that $M_T$
reaches $C_4U_0$ for the first time at some $T_*>0$. Evaluating Eq. \eqref{eq:EE_bootstrap} at $T_*$ gives $2C_2U_0 \le C_2U_0+C_3(1+2C_2)^2U_0^2$, 
which is impossible for sufficiently small $U_0>0$. Thus, by continuity,
\begin{equation}\label{eq:EE_j_decay}
    M_T\le C_4U_0, 
\end{equation}
where $C_4$ is independent of $T$. Substituting this bound into Eqs. 
\eqref{eq:EE_s_estimate} and
\eqref{eq:EE_xi_estimate}, we conclude that
\begin{equation}
\label{eq:EE_SI_decay}
    |s(t)|+\norm{\xi(t)}_{\mathrm{TV}}
    \le
    C_5e^{-\kappa t}U_0,
    \qquad t \in \mathbb{R}_+,
\end{equation}
for some $C_5>0$. 

\smallskip 

\textbf{Step 2b: Exponential stability of the recovered.} By Eq. \eqref{eq:EE_recovered_perturbation}, 
\begin{align}
    \norm{\zeta(t)}_{\mathrm{TV}}
    \le
    e^{-\varepsilon t}
    \norm{\zeta^\init}_{\mathrm{TV}}
    +
    \norm{\gamma_{IR}}_{L^\infty(\mathcal{I})}
    \int_0^t
    e^{-\varepsilon(t-u)}
    \norm{\xi(u)}_{\mathrm{TV}} \; \dd u.
\end{align}
Since $\kappa<\varepsilon$, Eq. \eqref{eq:EE_SI_decay} yields
\begin{equation}
    \norm{\zeta(t)}_{\mathrm{TV}}
    \le
    C_6e^{-\kappa t}
    \left(
        U_0+\norm{\zeta^\init}_{\mathrm{TV}}
    \right), 
\end{equation}
for some $C_6>0$. Combining the preceding estimates, we obtain, for some $C>0$,
\begin{equation} \label{eq:EE_local_exponential_stability}
    \norm{\mathbf X(t)-\mathbf X^\infty}_{\mathcal X}
    \le
    C e^{-\kappa t}
    \norm{\mathbf X^\init-\mathbf X^\infty}_{\mathcal X},
    \qquad t\in \mathbb{R}_+,
\end{equation}
provided that $\norm{\mathbf X^\init-\mathbf X^\infty}_{\mathcal X}$ is sufficiently small. Therefore, the unique endemic equilibrium is locally exponentially stable. 

\medskip 

\textbf{Step 3: Global exponential convergence to the endemic equilibrium.} We first establish uniform persistence of the infectious population, then prove global convergence to the endemic equilibrium, and finally use the local exponential stability established in \textbf{Step 2} to obtain exponential convergence.

\smallskip

\textbf{Step 3a: Uniform persistence of the infectious population.} Following the proof of Theorem \ref{thm:global_DFE} (recall also Lemma \ref{lem:positive_semigroup}), consider the functional $W(t)=\langle\nu_I(t),h\rangle$, which satisfies
\begin{align}
\frac{\dd}{\dd t}W(t)
&=
\langle\nu_I(t),L_I^\dagger h\rangle
+
\rho_S(t)B(t)h(0)
\\
&=
\big(\mathcal R_{\mathrm{kin}}\rho_S(t)-1\big)B(t).
\label{eq:EE_global_W_derivative}
\end{align}
Since $0\le\rho_S(t)\le1$ and $B(t)\le\norm{\beta_{SI}}_{L^\infty(\mathcal I)}\rho_I(t)$, Eq. \eqref{eq:DFE_Lyapunov_equivalence} implies $\left|\frac{\dd}{\dd t}W(t)\right| \le L W(t)$, where $L=(\mathcal  R_{\mathrm{kin}}+1)\norm{\beta_{SI}}_{L^\infty(\mathcal I)}/m$. Therefore, for every $0\le s\le t$,
\begin{equation}
\label{eq:EE_global_W_comparison}
    e^{-L(t-s)}W(t)
    \le W(s)\le e^{L(t-s)}W(t).
\end{equation}

We now establish a lower bound on $B(t)$ in terms of $W(t)$. Fix $\tau >0$, as in the proof of Theorem \ref{thm:global_DFE} we get $B(t)\ge \frac{b_\tau}{M}W(t-\tau)$ for all $t \ge \tau$. Combining this inequality with Eq. \eqref{eq:EE_global_W_comparison}, we obtain
\begin{equation}
\label{eq:EE_global_B_lower}
    B(t)\ge c_\tau W(t),
    \qquad t\ge\tau,
\end{equation}
where $c_\tau=b_\tau e^{-L\tau}/M>0$. 

Next, we show that $W(t)$ cannot remain arbitrarily small at large times. For any fixed $T>0$ and $t\ge T$, the mild formulation of the recovered equation yields
\begin{align}
    \rho_R(t)
    &\le
    e^{-\varepsilon T}\rho_R(t-T)
    +
    \norm{\gamma_{IR}}_{L^\infty(\mathcal I)}
    \int_{t-T}^t
    e^{-\varepsilon(t-s)}\rho_I(s)\dd s
    \\
    &\le
    e^{-\varepsilon T}
    +
    \frac{\norm{\gamma_{IR}}_{L^\infty(\mathcal I)}}{m}
    \int_{t-T}^t W(s)\dd s
    \\
    &\le
    e^{-\varepsilon T}
    +
    \frac{T e^{LT}
    \norm{\gamma_{IR}}_{L^\infty(\mathcal I)}}{m}
    W(t),
\end{align}
where we used Eq. \eqref{eq:EE_global_W_comparison}. Combining this estimate with
$\rho_I(t)\le W(t)/m$ and conservation of the total population, we obtain
\begin{equation}
\label{eq:EE_global_S_lower}
    1-\rho_S(t)
    \le e^{-\varepsilon T}+C_T W(t),
    \qquad t\ge T,
\end{equation}
where $C_T=\frac{1}{m}\left(1+T e^{LT}\norm{\gamma_{IR}}_{L^\infty(\mathcal I)}   \right)$. Since $\rho_S^\infty=1/\mathcal R_{\mathrm{kin}}<1$, we may choose $T>0$ sufficiently large and then $\delta>0$ sufficiently small such that
\begin{equation}
    e^{-\varepsilon T}+C_T\delta
    <
    \frac{1-\rho_S^\infty}{2}.
\end{equation}
It follows from Eq. \eqref{eq:EE_global_S_lower} that, whenever $t\ge\max\{T,\tau\}$ and $W(t)\le\delta$, $\rho_S(t)>(1+\rho_S^\infty)/2$. Hence, by Eqs. \eqref{eq:EE_global_W_derivative} and \eqref{eq:EE_global_B_lower},
\begin{align}
    \frac{\dd}{\dd t}W(t)
    &\ge
    \frac{\mathcal R_{\mathrm{kin}}-1}{2}B(t)
    \\
    &\ge
    \frac{\mathcal R_{\mathrm{kin}}-1}{2}
    c_\tau W(t)
    \\
    &>0.
    \label{eq:EE_global_W_repulsion}
\end{align}
Therefore, every trajectory with $W(0)>0$ must eventually reach the level $\delta$, and it cannot cross this level downwards at any later time. We conclude that
\begin{equation}
\label{eq:EE_global_persistence}
    \liminf_{t\to+\infty}W(t)\ge\delta>0.
\end{equation}
By Eqs. \eqref{eq:DFE_Lyapunov_equivalence} and \eqref{eq:EE_global_B_lower}, this also implies
\begin{equation}
    \liminf_{t\to+\infty}\rho_I(t)>0,
    \qquad
    \liminf_{t\to+\infty}B(t)>0.
\end{equation}

Finally, the susceptible equation satisfies
\begin{equation}
    \frac{\dd}{\dd t}\rho_S(t)
    \ge
    \varepsilon-
    \big(\varepsilon+
    \norm{\beta_{SI}}_{L^\infty(\mathcal I)}\big)
    \rho_S(t).
\end{equation}
Consequently, $\rho_S(t)$ is bounded away from zero for sufficiently large $t$. In particular, there exists $t_0>0$ such that
\begin{equation}
\label{eq:EE_global_positive_bounds}
    \inf_{t\ge t_0}\rho_S(t)>0,
    \qquad
    \inf_{t\ge t_0}B(t)>0, 
    \qquad
    \inf_{t\ge t_0}A(t)>0,  
\end{equation}
where we defined $A(t)=\rho_S(t)B(t)$. 

\smallskip

\textbf{Step 3b: Convergence of the macroscopic quantities.} We now establish the convergence of the macroscopic quantities $\rho_S(t)$, $A(t)$, and $B(t)$ to their endemic equilibrium values. To this end, we construct a suitable Lyapunov functional, exploiting the uniform persistence established in \textbf{Step 3a}.

Define the nonnegative kernel
\begin{equation}
\label{eq:EE_global_kernel}
    k(t)=\langle T_I(t)\delta_0,\beta_{SI}\rangle,
    \qquad t\in \mathbb{R}_+.
\end{equation}
By the definition of the Kinetic Reproduction Number, $\int_0^{+\infty}k(t)\dd t
=\mathcal R_{\mathrm{kin}}$. We introduce the normalized kernel
\begin{equation}
\label{eq:EE_global_normalized_kernel}
    p(t)=\frac{k(t)}{\mathcal R_{\mathrm{kin}}},
    \qquad
    \Psi(t)=\int_t^{+\infty}p(s)\dd s.
\end{equation}
Then $p(t) \ge 0$, $\int_0^{+\infty}p(t)\dd t=1$, and $\Psi(0)=1$. Moreover, the exponential contractivity of $T_I$
implies
\begin{equation}
\label{eq:EE_global_kernel_decay}
    p(t)\le
    \frac{\norm{\beta_{SI}}_{L^\infty(\mathcal I)}}
    {\mathcal R_{\mathrm{kin}}}e^{-\varepsilon t},
    \qquad
    \Psi(t)\le C_1 e^{-\varepsilon t}, 
\end{equation}
for some $C_1>0$. 

Recall Eq. \eqref{eq:EE_global_positive_bounds}, for $t\ge t_0$, introduce the normalized quantities
\begin{equation}
\label{eq:EE_global_normalized_variables}
    x(t)=\frac{\rho_S(t)}{\rho_S^\infty},
    \qquad
    y(t)=\frac{B(t)}{B^\infty},
    \qquad
    z(t)=\frac{A(t)}{A^\infty}.
\end{equation}
Since $A^\infty=\rho_S^\infty B^\infty$, these quantities satisfy $z(t)=x(t)y(t)$. By Eq. \eqref{eq:EE_global_positive_bounds} and the boundedness of the total population, $x$, $y$, and $z$ are bounded above and away from zero on $[t_0,+\infty)$.

The mild formulation of the infected equation, starting at time $t_0$, gives
\begin{equation}
    \nu_I(t)
    =
    T_I(t-t_0)\nu_I(t_0)
    +
    \int_{t_0}^t
    A(s)T_I(t-s)\delta_0\;\dd s.
\end{equation}
Taking the $\beta_{SI}$-weighted moment, we obtain the renewal equation
\begin{equation}
\label{eq:EE_global_renewal}
    B(t)
    =
    b_0(t-t_0)
    +
    \int_{t_0}^t k(t-s)A(s)\dd s,
\end{equation}
where $b_0(u)=\langle T_I(u)\nu_I(t_0),\beta_{SI}\rangle$. Since $B^\infty=\mathcal R_{\mathrm{kin}}A^\infty$,
Eq. \eqref{eq:EE_global_renewal} becomes
\begin{equation}
\label{eq:EE_global_normalized_renewal}
    y(t)
    =
    \frac{b_0(t-t_0)}{B^\infty}
    +
    \int_0^{t-t_0}p(a)z(t-a)\dd a.
\end{equation}
Define
\begin{equation}
\label{eq:EE_global_y0}
    y_0(t)
    =
    \Psi(t-t_0)
    +
    \int_0^{t-t_0}p(a)z(t-a)\dd a.
\end{equation}
Using Eq. \eqref{eq:EE_global_normalized_renewal}, we have
\begin{equation}
    y(t)-y_0(t)
    =
    \frac{b_0(t-t_0)}{B^\infty}
    -
    \Psi(t-t_0).
\end{equation}
The exponential contractivity of $T_I$ and Eq. \eqref{eq:EE_global_kernel_decay} imply that
\begin{equation}
\label{eq:EE_global_y_error}
    |y(t)-y_0(t)|
    \le C_2 e^{-\varepsilon(t-t_0)},
    \qquad t\ge t_0,
\end{equation}
for some $C_2>0$.

Consider the function $G(u)=u-1-\log u$ for all $u>0$. It satisfies $G(u)\ge0$, with equality if and only if $u=1$. Consider the functional
\begin{equation}
\label{eq:EE_global_Lyapunov}
    \mathcal V(t)
    =
    \rho_S^\infty G(x(t))
    +
    A^\infty
    \int_{t_0}^t
    \Psi(t-s)G(z(s))\dd s,
    \qquad t\ge t_0.
\end{equation}
Since $x(t),z(t)>0$ and $\Psi\ge0$,
we have $\mathcal V(t)\ge0$. Direct calculations lead to 
\begin{align}
    \frac{\dd}{\dd t}\mathcal V(t)
    =
    -\varepsilon\rho_S^\infty
    \frac{(x(t)-1)^2}{x(t)}
    +
    A^\infty
    \left[
    1-\frac{1}{x(t)}-\log x(t)-\log y(t)
    +y(t)-y_0(t)
    +
    \int_0^{t-t_0}
    p(a)\log z(t-a)\dd a
    \right].
    \label{eq:EE_global_Lyapunov_derivative}
\end{align}
To estimate the last integral, observe that $\Psi(t-t_0)+\int_0^{t-t_0}p(a)\dd a=1$. Hence, Jensen's inequality for the concave function $\log$ gives
\begin{align}
    \int_0^{t-t_0}
    p(a)\log z(t-a)\dd a
    &\le
    \log\left(
    \Psi(t-t_0)
    +
    \int_0^{t-t_0}
    p(a)z(t-a)\dd a
    \right)
    \\
    &=\log y_0(t).
\end{align}
Consequently,
\begin{align}
    \frac{\dd}{\dd t}\mathcal V(t)
    \le
    -\varepsilon\rho_S^\infty
    \frac{(x(t)-1)^2}{x(t)}
    +
    A^\infty
    \left[
    1-\frac{1}{x(t)}-\log x(t)
    +y(t)-y_0(t)
    +\log\frac{y_0(t)}{y(t)}
    \right].
\end{align}
Since $1-1/u-\log u\le0$ for all $u>0$, we obtain
\begin{equation}
\label{eq:EE_global_Lyapunov_preestimate}
    \frac{\dd}{\dd t}\mathcal V(t)
    \le
    -\varepsilon\rho_S^\infty
    \frac{(x(t)-1)^2}{x(t)}
    +
    A^\infty
    \left[
    y(t)-y_0(t)
    +\log\frac{y_0(t)}{y(t)}
    \right].
\end{equation}

Since $z$ is uniformly bounded above and away from zero, there exist $0<z_{\min}\le z_{\max}$ such that $z_{\min}\le z(t)\le z_{\max}$ for all $t\ge t_0$. Recalling that $\Psi(u)+\int_0^u p(a)\dd a=1$ and $p\ge0$, we obtain $\min\{1,z_{\min}\} \le y_0(t)\le \max\{1,z_{\max}\}$. Thus, both $y$ and $y_0$ are uniformly bounded above and away from zero. Therefore, the logarithm is Lipschitz on a compact interval containing the ranges of $y$ and $y_0$. In particular, $\left| y(t)-y_0(t)+\log\frac{y_0(t)}{y(t)} \right| \le C_3|y(t)-y_0(t)|$, for some $C_3>0$. Using Eq. \eqref{eq:EE_global_y_error} in Eq. \eqref{eq:EE_global_Lyapunov_preestimate}, we conclude that
\begin{equation}
\label{eq:EE_global_Lyapunov_estimate}
    \frac{\dd}{\dd t}\mathcal V(t)
    \le
    -\varepsilon\rho_S^\infty
    \frac{(x(t)-1)^2}{x(t)}
    +
    C_4 e^{-\varepsilon(t-t_0)}, 
\end{equation}
for some $C_4>0$. Integrating over $[t_0,T]$ and using $\mathcal V(T)\ge0$,
we obtain
\begin{equation}
\varepsilon\rho_S^\infty
\int_{t_0}^{T}
\frac{(x(t)-1)^2}{x(t)}\dd t
\le
\mathcal V(t_0)+\frac{C_4}{\varepsilon}.
\end{equation}
Since the right-hand side is independent of $T$,
letting $T\to+\infty$ yields
\begin{equation}
\label{eq:EE_global_x_integrability}
    \int_{t_0}^{+\infty}
    \frac{(x(t)-1)^2}{x(t)}\dd t
    <+\infty.
\end{equation}
Since $x$ is bounded above and away from zero,
this implies
\begin{equation}
    \int_{t_0}^{+\infty}(x(t)-1)^2\dd t
    <+\infty.
\end{equation}
Moreover, the susceptible equation in system \eqref{eq:kinetic_measure_system} shows that $\frac{\dd}{\dd t}x(t)$ is bounded, so $x(t)$ is uniformly continuous.
By Barbalat's lemma it follows that
\begin{equation}
\label{eq:EE_global_S_convergence}
    \lim_{t\to+\infty}x(t)=1,
    \qquad\text{that is,}\qquad
    \lim_{t\to+\infty}\rho_S(t)=\rho_S^\infty.
\end{equation}

We now focus on $B(t)$ and $A(t)$. First, observe that $B$ is uniformly continuous. Indeed, for every $u>0$, the mild formulation gives
\begin{align}
    |B(t+u)-B(t)|
    \le
    \norm{T_I^\dagger(u)\beta_{SI}
    -\beta_{SI}}_{L^\infty(\mathcal I)}
    +
    u\norm{\beta_{SI}}_{L^\infty(\mathcal I)}^2.
\end{align}
The right-hand side tends to zero as $u\to0^+$, uniformly in $t\in \mathbb{R}_+$, by the strong continuity of the backward semigroup on $C(\mathcal I)$. Since $\rho_S$ is uniformly continuous and bounded, the incidence $A(t)=\rho_S(t)B(t)$ is uniformly continuous. Therefore, $\frac{\dd}{\dd t}\rho_S(t)  =\varepsilon(1-\rho_S(t))-A(t)$ is uniformly continuous. Together with Eq. \eqref{eq:EE_global_S_convergence} and Barbalat's lemma, this yields
\begin{equation}
\label{eq:EE_global_S_derivative_convergence}
    \lim_{t\to+\infty}
    \frac{\dd}{\dd t}\rho_S(t)=0.
\end{equation}
Consequently,
\begin{equation}
\label{eq:EE_global_A_convergence}
    \lim_{t\to+\infty}A(t)
    =
    \varepsilon(1-\rho_S^\infty)
    =A^\infty.
\end{equation}
Since $\rho_S^\infty>0$, we also obtain
\begin{equation}
\label{eq:EE_global_B_convergence}
    \lim_{t\to+\infty}B(t)
    =
    \frac{A^\infty}{\rho_S^\infty}
    =B^\infty.
\end{equation}

\smallskip

\textbf{Step 3c: Convergence in total variation and exponential rate.}
We now prove convergence of the complete measure-valued solution. Recall Eq. \eqref{eq:EE_infected_perturbation}, by exponential contractivity,
\begin{equation}
\label{eq:EE_global_xi_estimate}
    \norm{\xi(t)}_{\mathrm{TV}}
    \le
    e^{-\varepsilon t}
    \norm{\xi^\init}_{\mathrm{TV}}
    +
    \int_0^t
    e^{-\varepsilon(t-s)}
    |A(s)-A^\infty|\dd s.
\end{equation}
Thus, Eq. \eqref{eq:EE_global_A_convergence} implies 
\begin{equation}
\label{eq:EE_global_I_convergence}
    \lim_{t\to+\infty}
    \norm{\nu_I(t)-\nu_I^\infty}_{\mathrm{TV}}
    =0.
\end{equation}
Similarly, from Eq. \eqref{eq:EE_recovered_perturbation} it follows 
\begin{align}
    \norm{\zeta(t)}_{\mathrm{TV}}
    \le
    e^{-\varepsilon t}
    \norm{\zeta^\init}_{\mathrm{TV}}
    +
    \norm{\gamma_{IR}}_{L^\infty(\mathcal I)}
    \int_0^t
    e^{-\varepsilon(t-s)}
    \norm{\xi(s)}_{\mathrm{TV}}\dd s.
\end{align}
Using Eq. \eqref{eq:EE_global_I_convergence},
we conclude that
\begin{equation}
\label{eq:EE_global_R_convergence}
    \lim_{t\to+\infty}
    \norm{\nu_R(t)-\nu_R^\infty}_{\mathrm{TV}}
    =0.
\end{equation}
Combining Eqs. \eqref{eq:EE_global_S_convergence}, \eqref{eq:EE_global_I_convergence}, and \eqref{eq:EE_global_R_convergence}, we obtain
\begin{equation}
\label{eq:EE_global_convergence}
    \lim_{t\to+\infty}
    \norm{\mathbf X(t)-\mathbf X^\infty}_{\mathcal X}
    =0.
\end{equation}

It remains to establish the exponential convergence rate. By Eq. \eqref{eq:EE_global_convergence}, there exists $t_*>0$ such that $\mathbf X(t_*)$ belongs to the neighborhood of $\mathbf X^\infty$ in which the local exponential
stability estimate \eqref{eq:EE_local_exponential_stability} holds. Applying that estimate with initial time $t_*$ and using the autonomy of the system, we obtain
\begin{equation}
    \norm{\mathbf X(t)-\mathbf X^\infty}_{\mathcal X}
    \le
    C e^{-\kappa(t-t_*)}
    \norm{\mathbf X(t_*)-\mathbf X^\infty}_{\mathcal X},
    \qquad t\ge t_*. 
\end{equation}
Enlarging the multiplicative constant to account for the finite interval $[0,t_*]$, we obtain Eq. \eqref{eq:EE_exponential_convergence}. 
\end{proof}

\subsection{Distance between local and global equilibria} 

We now want to show that the endemic equilibrium \eqref{eq:nonconstant_endemic_equilibrium_S}--\eqref{eq:nonconstant_endemic_equilibrium_R}, which is a global equilibrium (recall Section \ref{sec:equilibria}) is not a local equilibrium. Interestingly, this contrasts with the models usually analyzed in the literature (e.g., \cite{BonTosZan, BonBor}). For ease of exposition, we assume constant transition rates, namely: 
\begin{equation} \label{eq:transition_rates_constant}
    \beta_{SI}(v)=\beta, \qquad \gamma_{IR}(v)=\gamma
\end{equation}
for some $\beta, \gamma>0$. 

\begin{remark}
The compartment masses $\rho_S$, $\rho_I$, and $\rho_R$ solve 
\begin{equation}\label{eq:system_macro_constant}
\begin{cases}
\displaystyle
\frac{\dd}{\dd t} \rho_S(t)
= -\beta\rho_S(t)\rho_I(t)+\varepsilon\bigl(1-\rho_S(t)\bigr),\\
\displaystyle
\frac{\dd}{\dd t} \rho_I(t)
= \beta\rho_S(t)\rho_I(t)-(\gamma + \varepsilon) \rho_I(t),\\
\displaystyle
\frac{\dd}{\dd t} \rho_R(t)
= \gamma \rho_I(t)-\varepsilon \rho_R(t).\\
\end{cases}
\end{equation}
The corresponding classical Basic Reproduction Number is $\mathcal{R}_0=\beta/(\gamma + \varepsilon)$ \cite{vandenDriWat}. For constant transition rates, $\mathcal R_{\mathrm{kin}}$ reduces to $\mathcal{R}_0$. Indeed, $T_I(t)=e^{-(\gamma+\varepsilon)t}P_I(t)$
and mass conservation gives $\left\langle 1,P_I(t)\delta_0\right\rangle=1$. 
Consequently, 
\begin{align}
    \mathcal R_{\mathrm{kin}}
    =\int_0^{+\infty}
    \left\langle T_I(t)\delta_0, \beta\right\rangle
    \dd t
    =\beta\int_0^{+\infty}
    e^{-(\gamma+\varepsilon)t}\dd t
    =\frac{\beta}{\gamma+\varepsilon}
    =\mathcal R_0. 
\end{align}
This demonstrates that our definition of the Kinetic Reproduction Number is consistent with the classical Basic Reproduction Number. 
\end{remark}

It is easy to see that the endemic equilibrium \eqref{eq:nonconstant_endemic_equilibrium_S}--\eqref{eq:nonconstant_endemic_equilibrium_R} simplifies as 
\begin{align} 
\rho_S^\infty
&=
\frac{\gamma + \varepsilon}{\beta}, \label{eq:constant_endemic_equilibrium_S}
\\
\displaystyle
\nu_I^\infty
&=
\varepsilon 
\frac{\beta-\gamma-\varepsilon}{\beta}\int_0^{+\infty}e^{-(\gamma+\varepsilon)t}P_I(t)\delta_0\;\dd t, \label{eq:constant_endemic_equilibrium_I}
\\
\displaystyle
\nu_R^\infty
&=
\gamma\int_0^{+\infty}
e^{-\varepsilon t}P_R(t)
\nu_I^\infty\dd t. \label{eq:constant_endemic_equilibrium_R}
\end{align}
The following result holds. 

\begin{proposition} \label{prop:wasserstein_equilibria}
Refer to Eqs. \eqref{eq:constant_endemic_equilibrium_I}--\eqref{eq:constant_endemic_equilibrium_R}, Section \ref{sec:equilibria}, and assume $\mathcal{R}_\mathrm{kin}=\mathcal{R}_0>1$. Define the probability measures
\begin{equation}
    \widehat{\nu}_I^\infty
    =\frac{\nu_I^\infty}{\norm{\nu_I^\infty}_\mathrm{TV}},
    \quad
    \widehat{\nu}_R^\infty
    =\frac{\nu_R^\infty}{\norm{\nu_R^\infty}_\mathrm{TV}}, 
    \quad 
    \widehat{\nu}_I^ \mathrm{eq}
    =\frac{\nu_I^ \mathrm{eq}}{\rho_I(t)}=\frac{1}{\textnormal{B}\left(\frac{2 \lambda}{\sigma^2}, \frac{2 \mu}{\sigma^2}\right)} v^{-1+\frac{2 \lambda}{\sigma^2}} (1-v)^{-1+\frac{2 \mu}{\sigma^2}} \dd v,
    \quad
    \widehat{\nu}_R^ \mathrm{eq}
    =\frac{\nu_R^ \mathrm{eq}}{\rho_R(t)}=\delta_0.
\end{equation}
Then, 
\begin{equation}  \label{eq:W1_infected_equilibrium}
    W_1(\widehat{\nu}_I^\infty,\widehat{\nu}_I^ \mathrm{eq})
    =
    \frac{\lambda\eta(\gamma+\varepsilon)}
    {(\lambda+\mu)
    [\lambda+\mu+\eta(\gamma+\varepsilon)]}
\end{equation}
and
\begin{equation}
    \label{eq:W1_recovered_equilibrium}
    W_1(\widehat{\nu}_R^\infty,\widehat{\nu}_R^ \mathrm{eq})
    =
    \frac{\varepsilon\eta\lambda}
    {(\mu+\varepsilon\eta)
    [\lambda+\mu+\eta(\gamma+\varepsilon)]}, 
\end{equation}
where $W_1$ denotes the $1$-Wasserstein distance. 
\end{proposition}

\begin{proof}
Let us start from the infected population. The equilibrium representation \eqref{eq:constant_endemic_equilibrium_I} yields 
\begin{equation} \label{eq:normalized_infected_resolvent}
    \widehat{\nu}_I^\infty
    =
    (\gamma+\varepsilon)\int_0^{+\infty}
    e^{-(\gamma+\varepsilon)t}P_I(t)\delta_0\dd t.
\end{equation} 
Since $\delta_0$ is stochastically dominated by every probability measure supported on $\mathcal{I}$, $\widehat{\nu}_I^{\mathrm{eq}}$ is invariant under $P_I(t)$, and $P_I(t)$ preserves the stochastic domination \cite{ShaSha}, we obtain
\begin{equation}
    P_I(t)\delta_0
    \preceq_{\mathrm{st}}
    P_I(t)\widehat{\nu}_I^{\mathrm{eq}}
    =
    \widehat{\nu}_I^{\mathrm{eq}},
    \qquad t \in \mathbb{R}_+.
\end{equation}
Since $(\gamma + \varepsilon)\int_0^{+\infty} e^{-(\gamma + \varepsilon)t} \dd t=1$, by Eq. \eqref{eq:normalized_infected_resolvent}, after integrating over $t \in \mathbb{R}_+$, we obtain $\widehat{\nu}_I^\infty \preceq_{\mathrm{st}}  \widehat{\nu}_I^{\mathrm{eq}}$. This stochastic ordering allows us to compute the $1$-Wasserstein distance directly from the first moments. Indeed, the one-dimensional representation of the Wasserstein distance reads \cite{Vil}
\begin{equation}
\begin{split}
    W_1(\widehat{\nu}_I^\infty,\widehat{\nu}_I^\mathrm{eq})
    &=
    \int_\mathcal{I}\Big|\widehat{\nu}_I^\infty([0,v])-\widehat{\nu}_I^\mathrm{eq}([0,v])\Big|\dd v \\ 
    &=
    \int_\mathcal{I} \Big[ \widehat{\nu}_I^\infty([0,v])-\widehat{\nu}_I^\mathrm{eq}([0,v]) \Big]\dd v \\
    &=
    \int_\mathcal{I} v \; \widehat{\nu}_I^\mathrm{eq}(\dd v) -  \int_\mathcal{I} v \; \widehat{\nu}_I^\infty(\dd v), 
\end{split}
\end{equation}
where we have used $\widehat{\nu}_I^\infty \preceq_{\mathrm{st}}     \widehat{\nu}_I^{\mathrm{eq}}$ for the second equality. The first integral is equal to $\lambda/(\lambda+\mu)$. Since 
\begin{equation}
    \frac{\dd}{\dd t}
    \int_\mathcal{I} v(P_I(t)\delta_0)(\dd v)=\frac{\lambda}{\eta}
    -
    \frac{\lambda+\mu}{\eta}\int_\mathcal{I} v(P_I(t)\delta_0)(\dd v), 
\end{equation}
we get 
\begin{equation}
    \int_\mathcal{I} v(P_I(t)\delta_0)(\dd v)
    =
    \frac{\lambda}{\lambda+\mu}
    \left(
        1-e^{-(\lambda+\mu)t/\eta}
    \right).
\end{equation}
Hence, Eq. \eqref{eq:normalized_infected_resolvent} implies that 
\begin{equation}
    \int_\mathcal{I} v \; 
    \widehat{\nu}_I^\infty(\dd v)
    =
    \frac{\lambda}
    {\lambda+\mu+\eta(\gamma+\varepsilon)}.
\end{equation}
Therefore, Eq. \eqref{eq:W1_infected_equilibrium} follows. 

We now consider the recovered population. Note that 
\begin{equation}
    W_1(\widehat{\nu}_R^\infty,\widehat{\nu}_R^\mathrm{eq})
    =
    W_1(\widehat{\nu}_R^\infty,\delta_0)
    =
    \int_{\mathcal I}v\;
    \widehat{\nu}_R^\infty(\dd v).
\end{equation}
Eq. \eqref{eq:constant_endemic_equilibrium_R} yields
\begin{equation} \label{eq:normalized_recovered_resolvent}
    \widehat{\nu}_R^\infty
    =
    \varepsilon\int_0^{+\infty}
    e^{-\varepsilon t}
    P_R(t)\widehat{\nu}_I^\infty \dd t.
\end{equation}
In this case, we get 
\begin{align}
    \int_{\mathcal I}v\;
    (P_R(t)\widehat{\nu}_I^\infty)(\dd v)
    &=
    e^{-\mu t/\eta}
    \int_{\mathcal I}v\;\widehat{\nu}_I^\infty(\dd v) \\ 
    & =e^{-\mu t/\eta}
    \frac{\lambda}
    {\lambda+\mu+\eta(\gamma+\varepsilon)}.
\end{align}
Therefore, Eq. \eqref{eq:W1_recovered_equilibrium} follows from Eq. \eqref{eq:normalized_recovered_resolvent}. 
\end{proof}

Notice that $W_1(\widehat{\nu}_I^\infty,\widehat{\nu}_I^ \mathrm{eq}), W_1(\widehat{\nu}_R^\infty,\widehat{\nu}_R^ \mathrm{eq}) \in \mathcal{O}(\eta)$. Therefore, as $\eta \to 0$, the kinetic operators $Q_I$ and $Q_R$ become dominant relative to the non-kinetic operator $\mathbf{E}$, and both normalized equilibrium measures converge to their respective kinetic equilibria.

\section{Numerical simulations} \label{sec:num}

We conclude the analysis of model \eqref{eq:kinetic_measure_system} with some numerical simulations. The numerical algorithm is essentially the structure-preserving scheme introduced in \cite[Section 5.1]{BonBorFon}, to which we refer for the details. In the following we only highlight the differences. We then illustrate the results of Section \ref{sec:trends}, first for constant transition rates \eqref{eq:transition_rates_constant} and then for viral load-dependent rates.

\subsection{Numerical algorithm}

The viral load dynamics and the epidemiological operators are treated separately through an operator splitting, and the Fokker--Planck operators $Q_I$ and $Q_R$ are discretized with a Chang--Cooper-type scheme \cite{ChaCoo,ParZan}, which conserves mass, preserves nonnegativity, and captures the correct long-time behavior. The domain $\mathcal{I}=[0,1]$ is discretized with the uniform grid $v_j=j\Delta v$, $j\in\{0,\dots,M_v-1\}$, $\Delta v=1/(M_v-1)$. With respect to \cite{BonBorFon}, the following differences must be highlighted.

\emph{Compartments.} Susceptible agents do not carry a viral load, so only the mass $\rho_S$ is simulated. New infections enter $\nu_I$ through the Dirac delta $\delta_0$, which is represented by the first grid node $v_0$. By Proposition~\ref{prop:kinetic_regularization}, the recovered measure has the form \eqref{eq:recovered_decomposition}. We therefore represent the atom $A_R$ by a separate unknown, distinct from the regular part $r$ in the half cell $[0,\Delta v/2]$. The atomic mass satisfies 
\begin{equation}
    \frac{\dd}{\dd t}A_R(t)=\frac{\sigma^2}{2\eta}r(t,0^+)-\varepsilon A_R(t). 
\end{equation}
At the discrete level, we approximate $r(t,0^+)$ by $2m_{1/2}/\Delta v$, where $m_{1/2}$ is the mass of the regular part in $[0,\Delta v/2]$. The resulting transition rate from the half-cell to the atom is $\sigma^2/(\eta\Delta v)$.

\emph{Chang--Cooper weights.} The weights of the scheme depend on the cell integrals of the ratio between drift and diffusion, which in \cite{BonBorFon} are approximated by quadrature. Here the drift is linear and the diffusion is proportional to $v(1-v)$, so these integrals are computed in closed form: for $Q_I$,
\begin{equation}
\int_{v_j}^{v_{j+1}} \frac{\mu v-\lambda(1-v)+\frac{\sigma^2}{2}(1-2v)}{\frac{\sigma^2}{2}v(1-v)}\,\dd v =\Bigl(1-\frac{2\lambda}{\sigma^2}\Bigr)\log\frac{v_{j+1}}{v_j} +\Bigl(\frac{2\mu}{\sigma^2}-1\Bigr)\log\frac{1-v_j}{1-v_{j+1}},
\end{equation}
for $j\in\{1,\dots,M_v-3\}$. This means that at the interior nodes the discrete equilibrium is proportional to the Beta density \eqref{eq:beta} evaluated at the grid points. At the boundary cells the integral diverges, since the diffusion vanishes at $v=0$ and $v=1$. There, the flux leaving the boundary node is given by the drift alone, namely $\lambda f_0$ at $v=0$ and $\mu f_{M_v-1}$ at $v=1$, where $f_j$ denotes the numerical solution at $v_j$. For $Q_R$, the same ratio diverges at $v=0$. We therefore apply the exponential fitting to $\frac{\sigma^2}{2}v(1-v)f$
\begin{equation}
\int_{v_j}^{v_{j+1}} \frac{\mu v}{\frac{\sigma^2}{2}v(1-v)}\,\dd v =\frac{2\mu}{\sigma^2}\log\frac{1-v_j}{1-v_{j+1}},
\end{equation}
for $j\in\{0,\dots,M_v-3\}$, while at $v=1$ the outgoing flux is $\mu f_{M_v-1}$, as for $Q_I$. The boundary $v=0$ is treated through the atom $A_R$, as described above.

\emph{Time integration.} The discrete viral load operators $Q_I^\Delta$ and $Q_R^\Delta$ are time-independent and are pre-assembled. For $J\in\{I,R\}$, the matrix $Q_J^\Delta$ has nonnegative off-diagonal entries and zero column sums. Hence $\exp(\tau Q_J^\Delta/\eta)$ has nonnegative entries and unit column sums for every $\tau>0$. This means that the matrix exponential solves the semi-discrete viral load step exactly and preserves mass and nonnegativity for any time step. We use second-order Strang splitting: each time step consists of two half-steps of viral load evolution with a full epidemiological step between them. The latter is integrated by the classical fourth-order Runge--Kutta method.

\emph{Kinetic Reproduction Number and endemic equilibrium.} The Kinetic Reproduction Number can be computed without time integration, since $\mathcal R_{\mathrm{kin}}=\langle H_I,\beta_{SI}\rangle$, where $H_I$ is the unique solution of $(q-Q_I/\eta)H_I=\delta_0$ (see the proof of Theorem \ref{thm:nonconstant_endemic_equilibrium}). At the discrete level, we solve the tridiagonal system
\begin{equation}
    \left(D_q-\frac{1}{\eta}Q_I^\Delta\right)H_I^\Delta=e_0,
\end{equation}
where $D_q=\operatorname{diag}(q(v_0),\ldots,q(v_{M_v-1}))$ and $e_0$ is the unit vector corresponding to $v_0=0$. The coefficient matrix has nonpositive off-diagonal entries and is strictly diagonally dominant by columns. It is therefore a nonsingular M-matrix, and $H_I^\Delta$ is nonnegative. The discrete reproduction number is then $\mathcal R_{\mathrm{kin}}^\Delta=\sum_{j=0}^{M_v-1}\beta_{SI}(v_j)(H_I^\Delta)_j$. For constant rates, this formula recovers $\beta/(\gamma+\varepsilon)$ up to round-off. When $\mathcal R_{\mathrm{kin}}^\Delta>1$, we compute the endemic equilibrium from \eqref{eq:nonconstant_endemic_equilibrium_S}--\eqref{eq:nonconstant_endemic_equilibrium_R}, solving a second linear system with coefficient matrix $\varepsilon I-Q_R^\Delta/\eta$ for the recovered measure.

\emph{Parameters.} In all the tests we fix $\lambda=1$, $\mu=1.5$, $\sigma^2=0.1$, and $\varepsilon=0.01$. We take $\eta=1$ as the reference value, so that the epidemiological
operator $\mathbf{E}$ and the kinetic operator $\mathbf{Q}$ have equal weight in the system $\partial_t \boldsymbol{\nu} = \mathbf{E}(\boldsymbol{\nu},\boldsymbol{\nu}) + \frac{1}{\eta} \mathbf{Q}(\boldsymbol{\nu})$. We vary $\eta$ in two experiments: in Figure~\ref{fig:constant_w1}, we compare the time evolution for $\eta = 1,0.1,0.01$. In Figure~\ref{fig:variable_threshold}, we compute $\mathcal R_{\mathrm{kin}}^\Delta$ with $\eta$ sampled on a logarithmic grid between $10^{-3}$ and $10^2$. The discretization parameters are $M_v=251$ and $\Delta t=0.01$, except in Figure \ref{fig:constant_w1}, where $\Delta t=\min\{0.02,0.2\eta\}$, and in the critical case of Figure \ref{fig:variable_threshold}, where $\Delta t=0.02$. The initial data are $\rho_S^{\init}=0.999$, $\nu_I^{\init}$ uniform on $[0,0.2]$ with mass $10^{-3}$, and $\nu_R^{\init}=0$. 

\subsection{Test 1 -- Constant transition rates}

\begin{figure}[h!]
\centering
\includegraphics[width=\textwidth]{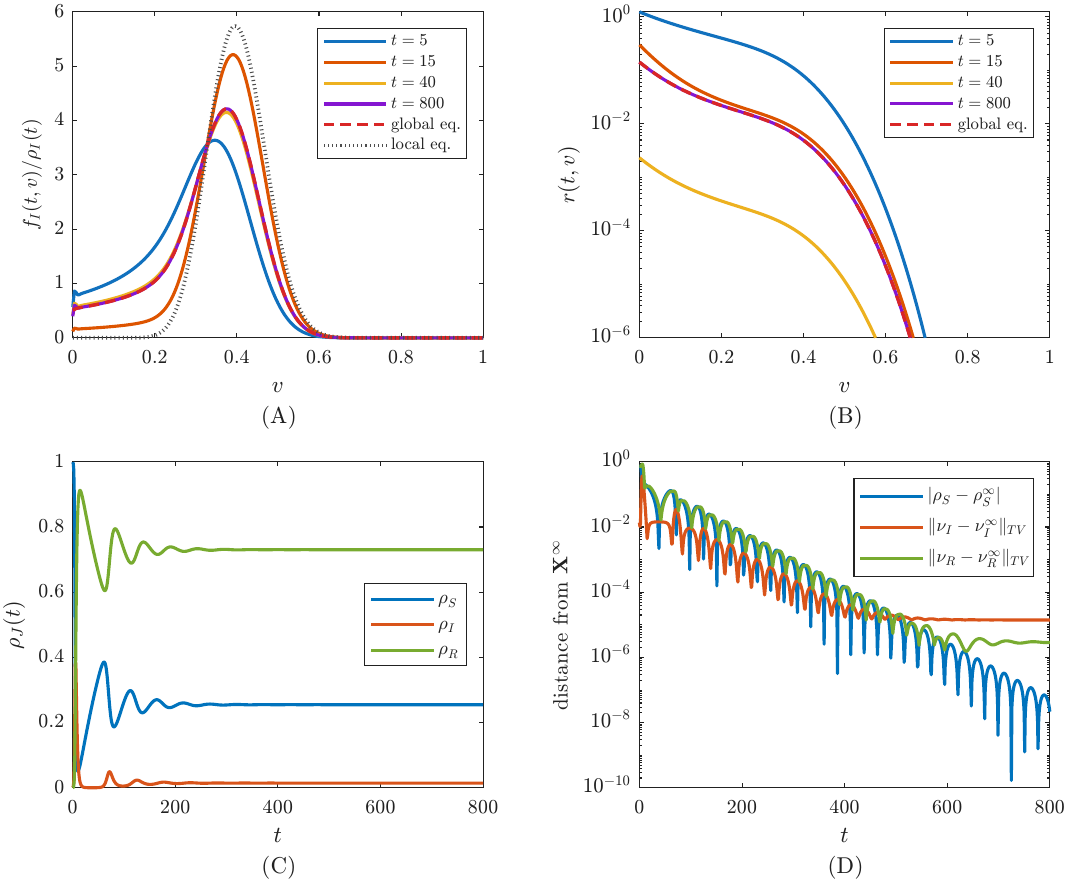}
\caption{Test 1, constant transition rates with $\beta=2$, $\gamma=0.5$, and $\eta=1$ ($\mathcal{R}_0\approx3.92$). (A) Normalized infected density $f_I(t,v)/\rho_I(t)$ at selected times. The dashed and dotted curves show the normalized endemic profile $\widehat{\nu}_I^\infty$ and the local Beta equilibrium
$\widehat{\nu}_I^{\mathrm{eq}}$, respectively. (B) Regular part $r(t,v)$ of the recovered measure at the same times, in semilog scale. The dashed curve shows the regular part at the endemic equilibrium, at the local equilibrium this regular part is absent. (C) Compartment masses $\rho_S$, $\rho_I$, and $\rho_R$. (D) Componentwise distances relative to the discrete endemic equilibrium: absolute distance for the susceptible mass and total variation distances for the infected and recovered measures.}
\label{fig:constant}
\end{figure}

We first consider the constant transition rates \eqref{eq:transition_rates_constant} with $\beta=2$ and $\gamma=0.5$, so that $\mathcal{R}_{\mathrm{kin}}=\mathcal{R}_0=\beta/(\gamma+\varepsilon)>1$. Figure \ref{fig:constant} shows the evolution of the solution toward the endemic equilibrium \eqref{eq:constant_endemic_equilibrium_S}--\eqref{eq:constant_endemic_equilibrium_R}. After a few epidemic waves, all the compartments converge exponentially fast to the equilibrium, in agreement with Theorem~\ref{thm:nonconstant_endemic_equilibrium}. In panel (A), the normalized infected density approaches the endemic profile $\widehat{\nu}_I^\infty$. This profile has more mass at low viral loads than the local Beta equilibrium $\widehat{\nu}_I^{\mathrm{eq}}$, since new infections enter at $v=0$. Panel (B) shows the convergence of the regular part of the recovered measure to its endemic profile. At equilibrium, most of the recovered mass belongs to the atom at $v=0$, not represented here.

\begin{figure}[h!]
\centering
\includegraphics[width=\textwidth]{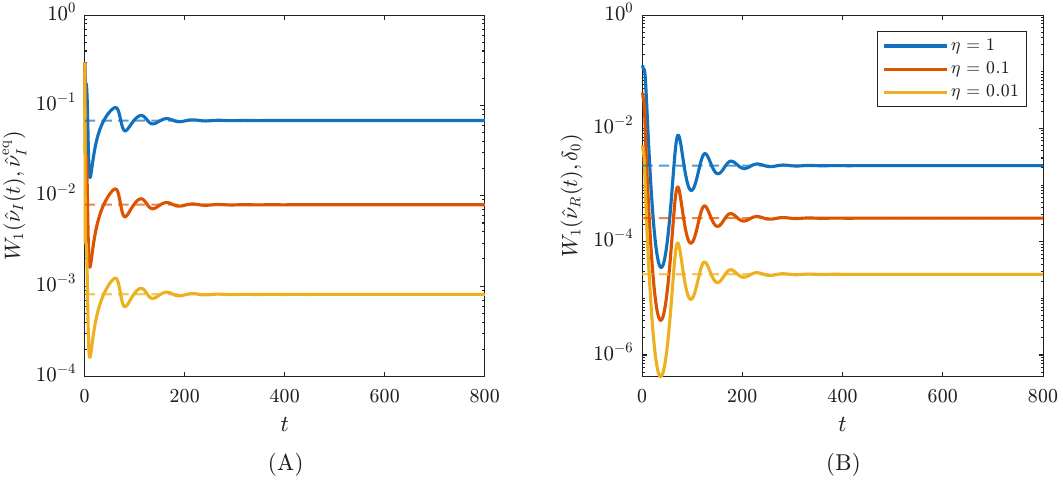}
\caption{Test 1. Constant transition rates as in Figure \ref{fig:constant},
with $\eta\in\{1,0.1,0.01\}$. (A) $1$-Wasserstein distance between the normalized infected distribution and the local normalized Beta equilibrium. (B) $1$-Wasserstein distance between the normalized recovered distribution and $\delta_0$. For each $\eta$, the horizontal dashed lines indicate the corresponding distances at endemic equilibrium, given by \eqref{eq:W1_infected_equilibrium} and \eqref{eq:W1_recovered_equilibrium}, respectively.} \label{fig:constant_w1}
\end{figure}

Figure \ref{fig:constant_w1} shows how the $1$-Wasserstein distance from local equilibrium depends on $\eta$. For $\eta=1,\,0.1,\,0.01$, we plot the distance $W_1$ from the normalized infected distribution to $\widehat{\nu}_I^{\mathrm{eq}}$ and from the normalized recovered distribution to $\delta_0$. In each case, the long-time values agree with the predictions of Proposition \ref{prop:wasserstein_equilibria}. These distances remain positive for $\eta>0$ and decrease as $\eta\to0$, on the scale of $\eta$ for the infected and $\varepsilon\eta$ for the recovered. 

\begin{remark}
The presence of an atom at $v=0$ in $\nu_R(t)$ (recall Proposition \ref{prop:kinetic_regularization}) is biologically consistent. Indeed, while some recovered individuals may still exhibit a residual viral load, others may have completely cleared the virus. The latter are represented by the Dirac mass at $v=0$, whose weight is always positive under biologically realistic initial conditions. 
\end{remark}

\subsection{Test 2 -- Viral load-dependent transition rates}

We now consider the transition rates
\begin{equation} \label{eq:transition_rates}
   \beta_{SI}(v)=\beta v, \qquad \gamma_{IR}(v)=\gamma(1-v),
\end{equation}
with $\gamma=0.5$. For $\eta=1$, let $\beta_c$ denote the value of $\beta$ for which $\mathcal R_{\mathrm{kin}}^\Delta=1$. Since $H_I^\Delta$ is independent of $\beta$, we have $\mathcal R_{\mathrm{kin}}^\Delta=\beta\langle H_I^\Delta,v\rangle$, which gives $\beta_c=1/\langle H_I^\Delta,v\rangle\approx0.937$. We consider the supercritical case $\beta=1.2$, the subcritical case $\beta=0.5$, and the critical case $\beta=\beta_c$.

\begin{figure}[h!]
\centering
\includegraphics[width=\textwidth]{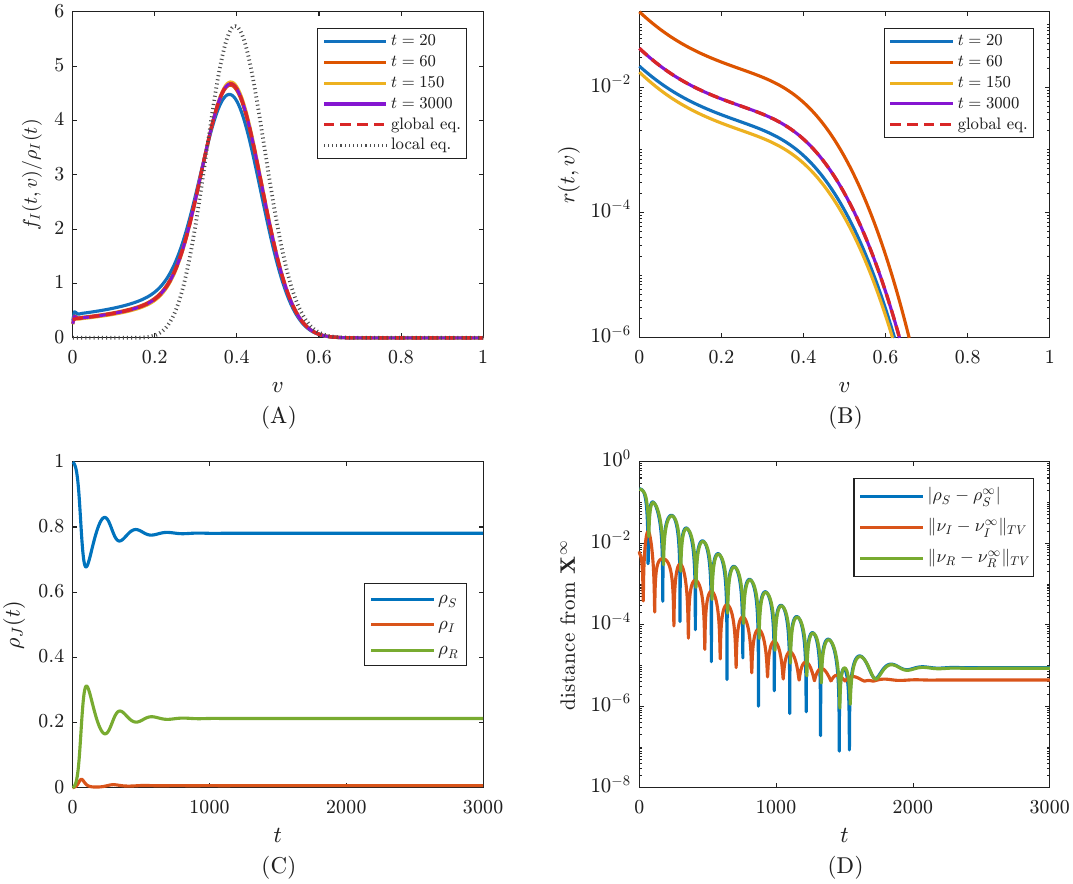}
\caption{Test 2. Viral load-dependent transition rates \eqref{eq:transition_rates} with $\beta=1.2$, $\gamma=0.5$, and $\eta=1$
($\mathcal R_{\mathrm{kin}}^\Delta\approx1.281$), corresponding to the supercritical case. (A) Normalized infected density $f_I(t,v)/\rho_I(t)$ at $t=20,\,60,\,150,\,3000$. The dashed and dotted curves show the normalized endemic profile $\widehat{\nu}_I^\infty$ and the local Beta equilibrium $\widehat{\nu}_I^{\mathrm{eq}}$, respectively. (B) Regular part $r(t,v)$ of the recovered measure at the same times, with a logarithmic vertical axis. The dashed curve shows the regular part at the endemic equilibrium, at
the local equilibrium this regular part is absent. (C) Compartment masses $\rho_S$, $\rho_I$, and $\rho_R$. (D) Componentwise distances relative to the discrete endemic equilibrium $\mathbf X^\infty=(\rho_S^\infty,\nu_I^\infty,\nu_R^\infty)$, measured by the absolute distance for the susceptible mass and the total variation norm for the infected and recovered measures.}
\label{fig:variable_supercritical}
\end{figure}

In the supercritical case, the solution approaches the endemic equilibrium computed from the linear systems described above. The decay of the componentwise errors in Figure \ref{fig:variable_supercritical} panel (D) is consistent with the exponential estimate \eqref{eq:EE_exponential_convergence} of Theorem \ref{thm:nonconstant_endemic_equilibrium}. As in Test 1, the normalized endemic profile of the infected differs from the local Beta equilibrium, and most of the recovered mass at equilibrium belongs to the atom at $v=0$.

\begin{figure}[h!]
\centering
\includegraphics[width=\textwidth]{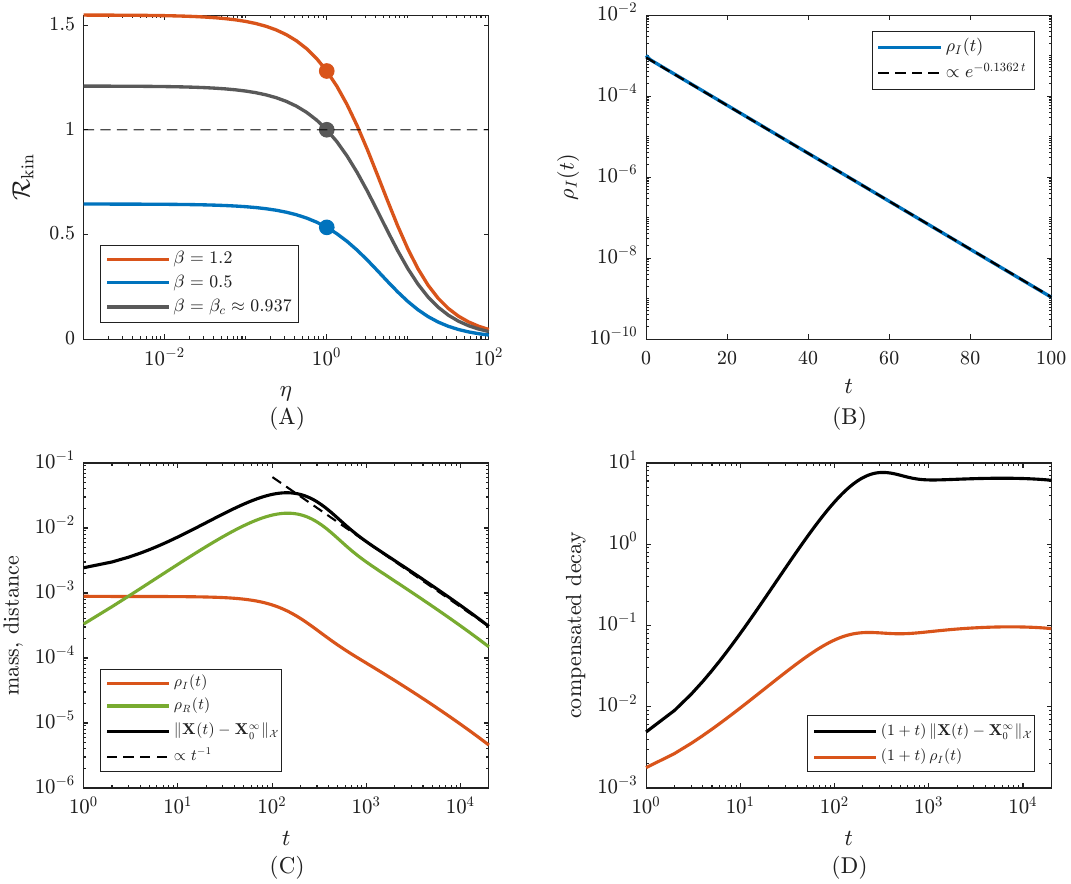}
\caption{Test 2. Viral load-dependent transition rates as in
Figure \ref{fig:variable_supercritical}. (A) Kinetic Reproduction Number as a function of $\eta$ for $\beta=1.2$, $\beta=0.5$, and $\beta=\beta_c\approx0.937$,
where $\beta_c$ is the critical value at $\eta=1$. The markers indicate the three simulations at $\eta=1$. (B) Infected mass $\rho_I(t)$ for $\beta=0.5$, $\gamma=0.5$, and $\eta=1$ ($\mathcal R_{\mathrm{kin}}^\Delta\approx0.534$), corresponding to the subcritical case, shown on a semilogarithmic scale. The dashed reference curve is proportional to $e^{s_0t}$, where $s_0\approx-0.136$ is the dominant eigenvalue of the infected subsystem linearized at the disease-free equilibrium $\mathbf X_0^\infty$. (C) Critical case ($\beta=\beta_c$ and $\eta=1$). Infected mass, recovered mass, and distance $\norm{\mathbf X(t)-\mathbf X_0^\infty}_{\mathcal X}$ on a log--log scale. The dashed line is proportional to $t^{-1}$. (D) Compensated distance $(1+t)\norm{\mathbf X(t)-\mathbf X_0^\infty}_{\mathcal X}$ and compensated infected mass $(1+t)\rho_I(t)$ up to $t=2\cdot10^4$ in the critical case ($\beta=\beta_c$ and $\eta=1$).}
\label{fig:variable_threshold}
\end{figure}

In the subcritical case, the infected mass decays exponentially, in agreement with Theorem \ref{thm:global_DFE}. In Figure \ref{fig:variable_threshold} panel~(B), its late-time decay follows the reference curve proportional to $e^{s_0t}$, where $s_0\approx-0.136$ is the dominant eigenvalue of the infected subsystem linearized at the disease-free equilibrium $\mathbf X_0^\infty$.

At the critical threshold, panel (C) of Figure \ref{fig:variable_threshold} shows the $t^{-1}$ decay of the distance to the disease-free equilibrium predicted by Theorem \ref{thm:nonconstant_critical}. In panel (D), the compensated distance $(1+t)\norm{\mathbf X(t)-\mathbf X_0^\infty}_{\mathcal X}$ and the compensated infected mass $(1+t)\rho_I(t)$ both level off after the transient, over a simulation extending to $t=2\cdot10^4$.

Finally, Figure \ref{fig:variable_threshold} panel (A) shows the dependence of the Kinetic Reproduction Number on $\eta$. As $\eta\to0$, averaging the transition rates over the local Beta equilibrium gives the limiting value $\beta\lambda/(\lambda\varepsilon+\mu(\gamma+\varepsilon))$. As $\eta$ increases, newly infected agents spend more time at low viral loads, where transmission is weaker and recovery faster. The computed reproduction number decreases and, for $\beta=1.2$, crosses $1$ at $\eta\approx2.50$. Thus, with the epidemiological parameters fixed, varying the viral load timescale takes the system from the supercritical to the subcritical regime.

\bigskip
\bigskip
\noindent\textbf{Code availability.} The MATLAB code will be published upon acceptance on \href{https://zenodo.org/}{Zenodo}. A preliminary version is available from the authors upon request.

\bigskip
\noindent\textbf{AI statement.} ChatGPT-6 Sol (OpenAI) was used to prepare Sections \ref{sec:ana_prop} and \ref{sec:trends}. All AI-generated suggestions were critically evaluated by the authors, and all arguments, calculations, and references in the final manuscript were independently verified. During this process, the authors replaced parts of the AI-proposed arguments with their own ideas. Finally, AI tools were used to proofread the final draft and improve the overall grammar. The authors take full responsibility for the content of this manuscript.

\bigskip
\noindent\textbf{Acknowledgments.} JB is a member and acknowledges the support of {\it Gruppo Nazionale di Fisica Matematica} (GNFM) of {\it Istituto Nazionale di Alta Matematica} (INdAM). MF acknowledges the support from the European Union’s Horizon Europe research and innovation programme under the Marie Skłodowska-Curie Doctoral Network DATAHYKING (Grant No. 101072546).

{\footnotesize
	\bibliographystyle{unsrt}
	\bibliography{biblio}
}

\end{document}